\documentclass[a4paper,11pt]{article}
\usepackage[margin=2.5cm]{geometry}
\usepackage[english]{babel}
\usepackage[utf8]{inputenc}
\usepackage[T1]{fontenc}
\usepackage[dvipsnames,svgnames]{xcolor}
\usepackage{enumitem}

\usepackage{fancyhdr}
\usepackage{hyperref}
\hypersetup{
    colorlinks = true,
    linkcolor = BrickRed,
    citecolor = ForestGreen,
    urlcolor = blue,
    pdfauthor = {T. Chaumont-Frelet, S. Lemaire, C. Marczewski},
    pdftitle = {Discrete functional analysis over star-shaped elements with application to the $hp$-a posteriori error control of polytopal methods}
}

\usepackage{amsmath,amsfonts,amssymb,amsthm}
\usepackage{mathtools}
\usepackage{mathrsfs}
\usepackage{dsfont}
\usepackage{stmaryrd}
\usepackage{newtxtext,newtxmath}
\usepackage{nicefrac}
\usepackage{cancel}
\usepackage{ulem}

\usepackage{float}
\usepackage{framed}
\usepackage{graphicx}
\usepackage{caption}
\usepackage{tikz}
\usetikzlibrary{angles,quotes}
\usetikzlibrary{calc,intersections,backgrounds}

\theoremstyle{plain}
\newtheorem{thm}{Theorem}[section]
\newtheorem{lem}[thm]{Lemma}
\newtheorem{prop}[thm]{Proposition}
\newtheorem{cor}[thm]{Corollary}

\theoremstyle{definition}
\newtheorem{defin}[thm]{Definition}

\theoremstyle{remark}
\newtheorem{rmk}[thm]{Remark}

\numberwithin{equation}{section}

\newcommand{\defi}{\coloneqq}
\newcommand{\ifed}{\eqqcolon}

\renewcommand{\bar}[1]{\overline{#1}}
\newcommand{\til}[1]{\widetilde{#1}}
\newcommand{\und}[1]{\underline{#1}}

\newcommand{\N}{\mathds{N}}
\newcommand{\Z}{\mathds{Z}}
\newcommand{\R}{\mathds{R}}
\newcommand{\C}{\mathds{C}}
\renewcommand{\S}{\mathds{S}}

\newcommand{\car}{\mathrm{card}}
\newcommand{\spa}{\mathrm{span}}
\DeclareMathOperator*{\esssup}{\mathrm{ess\,sup}}

\renewcommand{\d}{\mathrm{d}}
\DeclareMathOperator*{\Jac}{\mathrm{Jac}}
\DeclareMathOperator*{\Div}{\mathrm{div}}

\newcommand{\pol}{\mathbb{P}}

\newcommand{\M}{\mathcal{M}}
\newcommand{\T}{\mathcal{T}}
\newcommand{\F}{\mathcal{F}}

\usepackage{authblk}
\newcommand{\email}[1]{\href{mailto:#1}{#1}}

\title{Discrete functional analysis over star-shaped elements with application to the $hp$-a posteriori error control of polytopal methods}
\author[1]{Théophile Chaumont-Frelet\footnote{\email{theophile.chaumont@inria.fr}}}
\author[1]{Simon Lemaire\footnote{\email{simon.lemaire@inria.fr} (corresponding author)}}
\author[2,1]{Cyrian Marczewski\footnote{\email{cyrian.marczewski@uphf.fr}}}
\affil[1]{INRIA, Univ.~Lille, CNRS, UMR 8524--Laboratoire Paul Painlev\'e, F-59000 Lille, France}
\affil[2]{Universit\'e Polytechnique Hauts-de-France, CERAMATHS/DMATHS--FR CNRS 2037, F-59313 Valenciennes, France}

\begin{document}

\maketitle

\begin{abstract}
  We revisit some important discrete functional analysis tools in the particular context of sets that are star-shaped with respect to a ball.
  We establish, in particular, some boundary stability and $hp$-approximation results for $L^2$-projectors, as well as polynomial inverse inequalities.
  These novel results are not only $hp$-optimal, but also fully explicit, in the sense that all multiplicative constants can be computed in terms of the ambient dimension and of the chunkiness parameter of the set.
  They generalize standard results from the literature, essentially valid on simplices or parallelotopes (in the latter case for tensor-product polynomials).
  In the second part of this work, we provide an application of these discrete tools to the $hp$-a posteriori error analysis of HHO methods on (star-shaped) polytopal meshes. We devise a fully computable, guaranteed error estimator for the Poisson problem, for which we also establish $p$-explicit local efficiency.
\end{abstract}

\section{Introduction}

We are interested, in this article, in the $hp$-a posteriori error analysis of modern polytopal discretization schemes for PDE models. We have in mind, in particular, the hybrid high-order (HHO) method~\cite{DPELe:14,DPErn:15}, but the discrete functional analysis tools we develop herein are naturally of interest to other polytopal approaches (HDG, WG, VEM, DDR\ldots). Taking the HHO method as an example, the existing contributions so far towards its a posteriori error analysis essentially fall into two categories: (i) $h$-analyses over general partitions, as in~\cite{DPSpe:16} (cf.~also~\cite[Sec.~4.1]{DPDro:20}), and (ii) $hp$-analyses over standard (typically simplicial) meshes, as in~\cite{DoErn:26}. Bridging the gap between the two aforementioned categories, that is, performing $hp$-analyses over polytopal meshes, requires ad hoc theoretical results, valid over such general geometries. These results are also needed to perform the $hp$-a priori error analysis of the same methods (cf.~\cite{ADPRu:17,DoErn:26,DPHos:26}). The purpose of the present work is to start closing this gap.

Let us first review $hp$-analysis tools over standard meshes made up of simplices or parallelotopes. By standard, we have in mind that the mesh is matching, and that all physical elements thereof are affine-equivalent to a reference simplex or hypercube.\\
\noindent
$\bullet$ \textbf{$hp$-approximation.} Over standard meshes, by affine-equivalence, optimal $hp$-approximation can be inferred (even though this is not always done properly in the literature) from optimal $p$-approximation. It is hence sufficient to review $p$-approximation results. The most cited references in the $hp$-finite element literature are undoubtedly the seminal articles~\cite{BaSur:87b,BaSur:87a} by Babu\v{s}ka and Suri. \cite[Lem.~3.1]{BaSur:87b} establishes $H^m$-seminorms $p$-optimal approximation properties for a carefully crafted interpolation operator mapping to tensor-product polynomials over (two-dimensional) squares. Remarkably, the latter construction directly extends to standard polynomial spaces over triangles (cf.~\cite[Lem.~4.1]{BaSur:87a}), and carries also over to higher dimensions. For optimal $p$-approximation in tensor-product polynomial spaces over hypercubes, we also refer to~\cite[Thm.~5.1]{Melen:05}. Let us as well finally mention the two contributions~\cite[Sec.~4.5.4]{Schwa:98} and~\cite{Melen:05} for conforming $p$-interpolation in 2D.\\
$\bullet$ \textbf{$L^2$-projectors.} The analysis of nonconforming or discontinuous methods often makes use of $L^2$-orthogonal polynomial projectors. It is thus necessary to have at one's disposal optimal $hp$-approximation results for the latter. In the early work~\cite[Thm.~2.3]{CaQua:82}, optimal $L^2$-norm $p$-approximation results are established for $L^2$-projectors onto tensor-product polynomial spaces over hypercubes. By optimality of the $L^2$-projector, these results can be alternatively obtained as a by-product of~\cite[Lem.~3.1]{BaSur:87b} for $m=0$. The same reasoning shows optimal $L^2$-norm $p$-approximability of $L^2$-projectors onto standard polynomial spaces over simplices. What is often also useful in the analysis are boundary $hp$-approximation results. Optimal $L^2_\partial$-norm $p$-approximation results are proved for $L^2$-projectors over hypercubes and simplices in~\cite[Lem.~3.9]{HSSul:02} and~\cite[Thm.~4.1]{Chern:12}, respectively. Over simplices, it can also be obtained as a by-product of the boundary stability result for $L^2$-projectors of~\cite[Thm.~1.1]{MelWu:14}.\\
$\bullet$ \textbf{Inverse inequalities.} Polynomial inverse inequalities are typically needed to study the well-posedness of nonconforming/discontinuous methods. Over standard elements, $H^1-L^2$ inverse inequalities have been extensively studied in the literature, and their dependency with respect to $p$ made explicit. Seminal works include~\cite[Lem.~2.4]{CaQua:82} (cf.~also~\cite{BeMad:97}) for tensor-product polynomials over hypercubes, as well as~\cite[Thm.~4.76]{Schwa:98} over triangles/squares. Discrete trace inequalities, i.e.~$L^2_\partial-L^2$ inverse inequalities, have also been extensively studied, together with their dependency with respect to $p$, over standard elements. One may cite~\cite[Thm.~5]{WarHe:03} over simplices, as well as~\cite[Lem.~3.1]{BuErn:07}, valid over hypercubes for tensor-product polynomials (cf.~also~\cite[Thm.~4.76]{Schwa:98} over triangles/squares).

Over general polytopal meshes, for which no reference elements are available, $hp$-analysis tools have been much less explored. Let us review the state-of-the-art, keeping the same three categories as above.\\
$\bullet$ \textbf{$hp$-approximation.} In a first series of works~\cite{CGeHo:14,CDGHo:17,CDGeo:21}, a polynomial interpolant with optimal $H^m$-seminorms $hp$-approximation properties is constructed as follows. The physical element at hand is embedded into a super-simplex, over which one may invoke the optimal $hp$-approximation results of~\cite[Lem.~4.5]{BaSur:87a}. The resulting bounds in this case depend on the norms over the super-simplex of some global (from the computational domain to the whole space) extension of the function. A different avenue is explored in~\cite[Lem.~2.3]{ADPRu:17} in the context of star-shaped sets. Therein, $hp$-approximability is established in two steps. In the first one, the proof of the $p$-approximation result of~\cite[Lem.~3.1]{BaSur:87b} is revisited. The original proof hinges on Stein's (abstract) extension theorem for Lipschitz sets~\cite{Stein:70}, which is used to extend the function at hand from the reference simplex/hypercube to a reference bounding box. Reproducing the latter strategy over arbitrary star-shaped physical elements requires making sure that the boundedness modulus of the extension operator only depends on the chunkiness parameter of the set. In the second step, $p$-approximation being established, $hp$-approximation is demonstrated replicating the proof of~\cite[Lem.~4.5]{BaSur:87a}. Note that the proof of~\cite[Lem.~4.5]{BaSur:87a}, and therefore this last step, is actually flawed, as it crucially hinges on the fact that the $p$-optimal interpolant is a polynomial projector, which does not seem to be the case. The result itself of~\cite[Lem.~4.5]{BaSur:87a} does not seem straightforward, which also compromises the proofs in~\cite{CGeHo:14,CDGHo:17,CDGeo:21}.\\
$\bullet$ \textbf{$L^2$-projectors.} In this case similarly, optimal $L^2$-norm $hp$-approximation results for $L^2$-projectors over physical elements can be derived from general $hp$-approximation results (for $m=0$). As of boundary $hp$-approximation, we are not aware of any result in that direction for $L^2$-projectors over general sets.\\
$\bullet$ \textbf{Inverse inequalities.} Following a composite approach (that is, based on subtessellation), polynomial (both $H^1-L^2$ and $L^2_\partial-L^2$) inverse inequalities are established in~\cite{CGeHo:14,CDGHo:17,CDGeo:21} for essentially arbitrarily-shaped sets. For star-shaped geometries, the resulting $H^1-L^2$ inverse inequality is stated in~\cite[Cor.~4.24]{CDGeo:21}. A composite approach (in the vein of~\cite[Lem.~1.46]{DPErn:12}) is also adopted to demonstrate, based on the standard simplicial $L^2_\partial-L^2$ inverse inequality~\cite[Thm.~5]{WarHe:03}, the discrete trace inequality of~\cite[Lem.~2.4]{ADPRu:17}. 

In the first part of the present work, we revisit a number of discrete functional analysis results in the context of sets that are assumed to be star-shaped with respect to a ball. The relevant measure of regularity in the star-shaped case is the so-called chunkiness parameter $\varrho$, which essentially measures the roundness of the set. Our analysis strategy deliberately departs from the usual composite approach consisting in subtessellating the sets, and leverages instead the possibility offered by star-shaped geometries of radially representing their boundary. Section~\ref{se:star} lays the foundations of our approach. The cornerstone of our construction is a quantitative local Lipschitz-regularity result on the boundary representation of star-shaped sets (cf.~Lemma~\ref{le:lipschitz}) which, in turn, provides an explicit $W^{1,\infty}$-bound on this representation in terms of $\varrho$ (cf.~Proposition~\ref{pr:grad}). In Section~\ref{se:main}, we then proceed with establishing our discrete functional analysis results. The latter are restricted to the $H^1$ setting, which is sufficient for our a posteriori purposes. Let us describe these contributions.\\
$\bullet$ \textbf{$hp$-approximation (Section~\ref{sse:hp}).} The $W^{1,\infty}$-bound of Proposition~\ref{pr:grad} is instrumental in handcrafting an $H^1$-extension operator whose boundedness modulus can be explicitly estimated in terms of the chunkiness parameter of the set (cf.~Proposition~\ref{pr:extension}). In turn, this extension operator is leveraged to revisit, in the $H^1$ setting, the $p$-approximation theorem of~\cite[Lem.~3.1]{BaSur:87b}, yielding fully explicit $p$-approximation results (cf.~Theorem~\ref{th:p-bulk} and Corollary~\ref{co:p-trace}). From the latter, and the (explicit) Poincar\'e--Steklov inequality over star-shaped sets of Proposition~\ref{pr:poin-star}, we eventually establish optimal $hp$-approximation results with fully explicit multiplicative constants only depending on $\varrho$ and on the ambient dimension (cf.~Theorem~\ref{th:hp-bulk} and Corollary~\ref{co:hp-trace}). The $hp$-optimality property is achieved for a tailored constants-preserving $p$-optimal polynomial interpolant (see~\cite{Melen:05} for a similar idea). The general construction for arbitrary Sobolev exponents will be covered in our forthcoming article~\cite{CFLMa:26}.\\
$\bullet$ \textbf{$L^2$-projectors (Section~\ref{sse:l2}).} Optimal $L^2$-norm and $L^2_\partial$-norm $hp$-approximation results are established for $L^2$-projectors in Theorem~\ref{th:poin-frie}. Whereas the bulk estimate is, very classically, a direct consequence of Theorem~\ref{th:hp-bulk}, the boundary estimate does not readily follow from Corollary~\ref{co:hp-trace}. It crucially hinges on the (explicit) boundary stablity result for $L^2$-projectors established in Theorem~\ref{th:tr-proj}, which extends to star-shaped sets the standard simplicial result of~\cite[Thm.~1.1]{MelWu:14}.\\
$\bullet$ \textbf{Inverse inequalities (Section~\ref{sse:inv}).} Departing, there again, from the standard composite approach, we establish in Theorem~\ref{th:inv} an $hp$-optimal $H^1-L^2$ polynomial inverse inequality. The dependency of the multiplicative constant with respect to the chunkiness parameter of the set is made fully explicit (cf.~Appendix~\ref{ap:gamma}) in dimensions $2$ and $3$. In the limit of flat sets (i.e., as $\varrho\to 0$), our result exhibits a more favorable dependency upon chunkiness than~\cite[Cor.~4.24]{CDGeo:21} (cf.~Remark~\ref{re:gamma}). Note, though, that the results in~\cite{CDGeo:21} have been derived for more general, essentially arbitrary geometries. In turn, the combination of our $H^1-L^2$ inverse inequality with a multiplicative trace inequality over star-shaped sets yields an $hp$-optimal discrete trace inequality (cf.~Theorem~\ref{th:inv.tr}), with fully explicit multiplicative constant in dimensions $2$ and $3$.\\
Two important facts are worth insisting on at this point. The first fact is that all the aforediscussed results are valid for general star-shaped sets, without further (e.g., polytopal) assumption on their geometry. The second fact is that all these results can be guaranteed as soon as one is able to infer a lower bound on the chunkiness parameter of the set, which is often easily feasible.

In the second part of the present work, we perform the $hp$-a posteriori error analysis over star-shaped polytopal meshes of a large class of HHO discretizations for the Poisson model. These discretizations may differ by the polynomial degree of the bulk unknowns or by the choice of stabilization (including its scaling w.r.t.~$p$). The corresponding results are collected in Section~\ref{se:apost}. We devise a guaranteed error estimator (cf.~Theorem~\ref{th:reliab} where reliability is established) for which we show a $p$-explicit local efficiency result (cf.~Theorem~\ref{th:loc-eff}). Our estimator is fully computable as soon as one is able to estimate (from below) the local chunkiness parameters of the mesh elements. It comprises three contributions: a non-conformity part, which is based on a node-averaging conforming reconstruction over a matching simplicial submesh, a data oscillation part, and a stabilization part. Our results shall be compared (i) with the $h$-a posteriori error analysis for equal-order HHO of~\cite{DPSpe:16} (cf.~also~\cite[Sec.~4.1]{DPDro:20}) over general meshes, and (ii) with the $hp$-a posteriori error analysis for mixed-order HHO of~\cite{DoErn:26} over simplicial meshes (in this latter case, for a variable diffusion problem with mixed boundary conditions). Our results improve on the former in terms of $p$-dependency of the effectivity index, and on the latter in terms of geometric range of applicability. Compared to both, our estimator is also more compact, with a residual contribution limited to data oscillation. We believe such a design fully exploits the local conservativity property of the HHO method. Eventually, for the mixed-order version of the HHO method, and an appropriate $p$-scaling of the stabilization, we prove in 2D (and in 3D modulo validity of~\eqref{eq:kara-pasc}) $3/2$-order $p$-suboptimal efficiency for our (guaranteed) estimator (cf.~Remark~\ref{re:optim.p}). This last result is to be compared with~\cite[Thms.~5.5-5.6]{DoErn:26}, where the estimator (however valid for variable diffusion and mixed boundary conditions) is also $3/2$-order $p$-suboptimally efficient but is not $p$-optimally reliable (it suffers from $1/2$-order $p$-suboptimality).

The manuscript's material is organized as follows. In Section~\ref{se:star}, we first establish important facts about star-shaped sets. In Section~\ref{se:main}, we prove our main discrete functional analysis theorems. In Section~\ref{se:apost}, we discuss their application to the $hp$-a posteriori error analysis of HHO methods. Finally, in Appendices~\ref{ap:hyper} and~\ref{ap:technical}/\ref{ap:gamma}, we collect, respectively, basic results on hyperspherical coordinates and technical lemmas.

\section{Generalities on star-shaped sets} \label{se:star}

Let an integer $d\geq 2$ (the space dimension) be given. In what follows, we denote by $\cdot$ the inner product in $\R^d$, and by $|{\bullet}|(\defi\sqrt{{\bullet}\cdot{\bullet}})$ and $|{\bullet}|_{l^1}$, respectively, the Euclidean ($l^2$) and $l^1$ norms in $\R^d$. For any matrix $M\in\mathcal{M}_d(\R)$, we also let
\[\|M\|\defi\max_{|x| = 1} |Mx|.\]
For $x_0\in\R^d$ and $\delta>0$, we let $B(x_0,\delta)$ denote the open ball of radius $\delta$ centered at $x_0$, and we further let $\Box(x_0,\delta)\defi x_0+(-\delta,\delta)^d$ be the hypercube of center $x_0$ and side length $2\delta$.
Finally, for any bounded subset $X$ of $\R^d$, we let $h_X\defi\sup_{x,y\in X} |y-x|$ denote its diameter.

\begin{defin}[Star-shaped set]
  A bounded subset $X$ of $\R^d$ is said to be (strictly) \emph{star-shaped} with respect to a point $z\in\mathring{X}$ if, for all $x\in\bar{X}$ and all $t\in[0,1)$,
  \[(1-t)z+tx \in \mathring{X}.\]
  If $X$ is star-shaped with respect to every point in the ball $B(x_0,\delta)\subseteq\mathring{X}$, we say that $X$ is \emph{star-shaped} with respect to this ball.
\end{defin}
\noindent
Often, the radius of the ball $B(x_0,\delta)$ will be expressed with reference to the diameter of the set $X$, i.e.~$\delta=\varrho h_X$. The real number $\varrho\in(0,\frac12]$ is called \emph{chunkiness parameter} of the set $X$ (beware that the definition we adopt is inverse to that of~\cite[Def.~4.2.16]{BrSco:08}).
Remark that a star-shaped set is necessarily connected (it is actually contractible).
\begin{lem} \label{le:ray}
  Let $X$ be a bounded subset of $\R^d$ that is star-shaped with respect to $z\in\mathring{X}$. Then, any ray originating from $z$ intersects $\partial X$ at exactly one point.
\end{lem}
\begin{proof}
  Assume that there exists a ray with origin $z$ intersecting $\partial X$ at two distinct points $x$ and $y$.
  Without loss of generality, we can assume that $|z-x|<|z-y|$ (the symmetric case $|z-y|<|z-x|$ leads to the same contradiction).
  Then, there exists $t\in(0,1)$ such that $x=(1-t)z+ty$, which implies that $x\in\mathring{X}$ by star-shapedness.
  This is a contradiction, since $x \in \partial X$ by assumption.
\end{proof}

In what follows, we will make an extensive use of hyperspherical coordinates, which uniquely identify any point $x\in\R^d\setminus\{0\}$ by (i) its distance $r>0$ to the origin and (ii) its angular position, defined as a point $\omega$ on the unit hypersphere $\S^{d-1}$, in such a way that $x=r\omega$. We refer the reader to Appendix~\ref{ap:hyper} for further insight.
Following~\cite[Sec.~1.1.8]{Mazya:11}, we establish the next result.
\begin{lem}[Lipschitz regularity of the boundary] \label{le:lipschitz}
  Let $X$ be a bounded subset of $\R^d$ that is star-shaped with respect to a ball $B(x_0,\varrho h_X)$ for some $\varrho\in(0,\frac12]$. Let $(r,\omega)$ denote the hyperspherical coordinates system centered at $x_0$. Let $R:\S^{d-1}\to\R_+^*$ denote the radial representation of $\partial X$ in the latter system. Then, the function $R$ is locally Lipschitz on $\S^{d-1}$: for any $\varepsilon\in(0,1)$, and for any $x,y\in\partial X$ such that their respective angular positions $\omega_x, \omega_y$ satisfy $|\omega_y-\omega_x|<2\varepsilon$, there holds
  \begin{equation} \label{eq:lip}
    |R(\omega_y)-R(\omega_x)|\le \big(\eta(\varepsilon)\varrho^{-1}+\varepsilon\big)h_X\,|\omega_y-\omega_x|,
  \end{equation}
  where $\eta(\varepsilon)\defi\frac{1+\sqrt{1+\frac{2}{1-\varepsilon}}}{2}>1$ satisfies $\lim_{\varepsilon\to 0}\eta(\varepsilon)=\frac{1+\sqrt{3}}{2}$.
\end{lem}
\begin{proof}
  First, by Lemma~\ref{le:ray}, since $X$ is star-shaped with respect to $x_0\in\mathring{X}$, any ray originating from $x_0$ intersects $\partial X$ only once, therefore the radial representation $r=R(\omega)$ of the boundary is well-defined.
  The proof proceeds in two steps. Let $\varepsilon\in(0,1)$. Let $x,y\in\partial X$ be such that
  \begin{equation} \label{eq:angle}
    |\omega_y-\omega_x|<2\varepsilon.
  \end{equation}
  We first prove that
  \begin{equation} \label{eq:lip-1}   
    |y-x|\le \eta(\varepsilon)\varrho^{-1}h_X\,|\omega_y-\omega_x|.
  \end{equation}
  Then, we establish that
  \begin{equation} \label{eq:lip-2}
    |R(\omega_y)-R(\omega_x)|\le |y-x|+\varepsilon\,h_X\,|\omega_y-\omega_x|.
  \end{equation}  
  Combining these two estimates finally yields~\eqref{eq:lip}.

  \underline{Step 1:}
  Let $\varphi\in[0,\pi]$ denote the angle between $y-x_0$ and $x-x_0$ (defined by the relation $\cos\varphi = (y-x_0) \cdot (x-x_0) / |y-x_0| |x-x_0|$). Since $|\omega_y|=|\omega_x|=1$, there holds
  \[|\omega_y-\omega_x|^2=|\omega_y|^2 -2\,\omega_y\cdot\omega_x +|\omega_x|^2=2(1-\cos\varphi),\]
  whence $|\omega_y-\omega_x|=2\sin(\frac{\varphi}{2})$, and the condition~\eqref{eq:angle} is thus equivalent to $\varphi\in[0,2\arcsin\varepsilon)$.

  We claim that the straight line $\ell$ passing through $x$ and $y$ cannot intersect the ball $B(x_0,\varrho h_X/\eta)$, where we henceforth abbreviate $\eta(\varepsilon)$ as $\eta$.
  Indeed, suppose that there exists $z$ on this line such that $|z-x_0|\le\varrho h_X/\eta(<\varrho h_X)$.
  Since $X$ is star-shaped with respect to every point in $B(x_0,\varrho h_X)$, invoking Lemma~\ref{le:ray}, the point $z$ necessarily belongs to the interior of the segment $[x,y]$. Now, consider the triangles $x_0xz$ and $x_0yz$.
  Because $|x-x_0|\ge \varrho h_X$, $|y-x_0|\ge \varrho h_X$, and $|z-x_0|\le\varrho h_X/\eta$, we infer that
  \[|z-x_0|\le \frac{1}{\eta-1}|x-z|,\qquad|z-x_0|\le \frac{1}{\eta-1}|y-z|.\]
  \begin{figure}[h!]
    \begin{center}
      \begin{tikzpicture}
        \coordinate (X0) at (0, 0);
        \coordinate (X) at (5.02, 0.58);
        \coordinate (Y) at (2.85, 3.38);
        \coordinate (Z) at (3.9, 2.03);
        \def\r{1.2}
        \fill (X0) circle (2pt) node[below] {$x_0$};
        \draw[dashed] (X0) circle (\r);
        \draw (X0) circle (1.5*\r);
        \draw[red] (-2, 5) -- (4, 3);
        \draw[red] (4, 3) -- (3.5, 1);
        \draw[red] (3.5, 1) -- (8, -0.25) node[below] {$\partial X$};
        \draw[dashed, blue, shorten >=-2cm, shorten <=-2cm] (Y) node[above] {$\ell$} -- (X);
        \fill (X) circle (2pt) node[below] {$x$};
        \fill (Y) circle (2pt) node[below] {$y$};
        \draw[dashed] (X0) -- (X);
        \draw[dashed] (X0) -- (Y);
        \draw[OliveGreen] pic["$\varphi$", draw=OliveGreen, angle radius=10mm] {angle=X--X0--Y};
        \fill[orange] (Z) circle (2pt) node[below] {$z$};
        \draw[orange, dashed] (X0) -- (Z);
        \draw[orange] pic["$\widehat{x_0xz}$", draw=orange, angle radius=10mm] {angle=Z--X--X0};
      \end{tikzpicture}
    \end{center}
    \caption{Illustration for the proof of Lemma~\ref{le:lipschitz}. In solid black is depicted the ball $B(x_0,\varrho h_X)$, in dashed black the ball $B(x_0,\varrho h_X/\eta)$.}
  \end{figure}
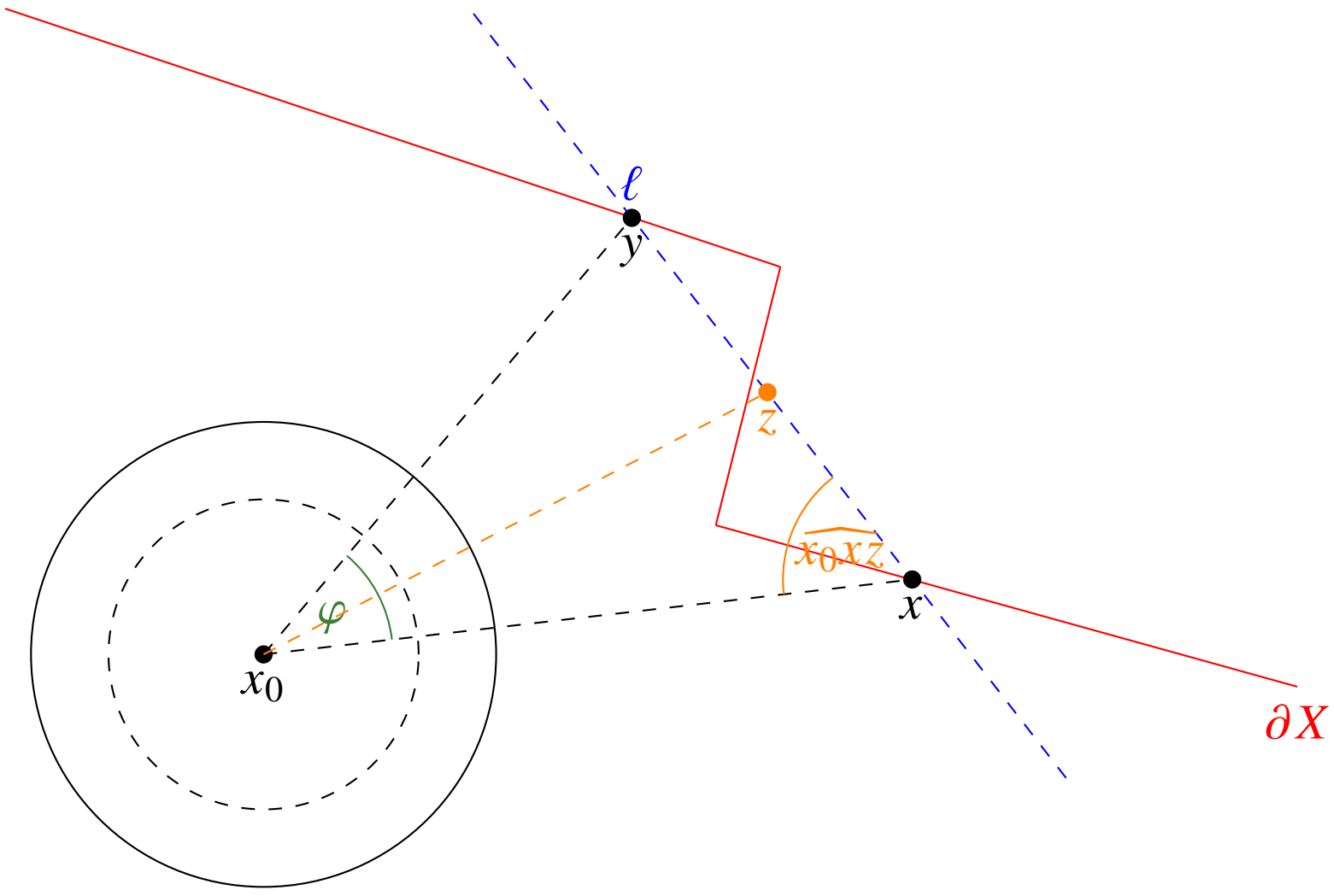
  
  \noindent
  By the law of cosines, there holds
  \[\cos(\widehat{x_0xz})=\frac{|x-z|^2+|x-x_0|^2-|z-x_0|^2}{2|x-z||x-x_0|}.\]
  By Young inequality, it comes
  \[\cos(\widehat{x_0xz})\geq 1-\frac{|z-x_0|^2}{2|x-z||x-x_0|}.\]
  Since $|z-x_0|\leq\frac{1}{\eta-1}|x-z|$ and $|z-x_0|\leq |x-x_0|/\eta$, we infer that $\cos(\widehat{x_0xz})\geq 1-\frac{1}{2\eta(\eta-1)}=\varepsilon$. The same conclusion can be reached for $\widehat{x_0yz}$.
  It follows that
  \[\widehat{x_0xz}\leq\arccos\varepsilon,
  \qquad
  \widehat{x_0yz}\leq\arccos\varepsilon.\]
  Hence,
  \[\varphi=\pi - \widehat{x_0xz} - \widehat{x_0yz}
  \geq \pi-2\arccos\varepsilon=2\arcsin\varepsilon,\]
  which contradicts \eqref{eq:angle}.
  Therefore, the line $\ell$ does not intersect $B(x_0,\varrho h_X/\eta)$.

  Now, by the law of sines, the (orthogonal) distance between $x_0$ and the line $\ell$ is equal to
  \[\frac{|x-x_0|\,|y-x_0|}{|y-x|}\sin\varphi.\]
  Since this distance is at least $\varrho h_X/\eta$ (because $\ell\cap B(x_0,\varrho h_X/\eta)=\emptyset$), we obtain
  \[|y-x|\le\frac{\eta}{\varrho h_X}|x-x_0|\,|y-x_0|\sin\varphi.\]
  Using that $|x-x_0|=R(\omega_x)\le h_X$ and $|y-x_0|=R(\omega_y)\le h_X$, we deduce that
  \[|y-x|\le\eta\varrho^{-1}h_X\sin\varphi.\]
  Since $\sin\varphi=2\sin(\tfrac\varphi2)\cos(\tfrac\varphi2)\le 2\sin(\tfrac\varphi2)=|\omega_y-\omega_x|$, we eventually obtain~\eqref{eq:lip-1}.

  \underline{Step 2:} We first write
  \[y-x = R(\omega_y)\omega_y - R(\omega_x)\omega_x
  =
  R(\omega_y)(\omega_y-\omega_x)
  +
  \bigl(R(\omega_y)-R(\omega_x)\bigr)\omega_x.\]
  Taking the inner product with $\omega_x$ and recalling that $|\omega_x|=1$ gives
  \[(y-x)\cdot \omega_x
  =
  R(\omega_y)(\omega_y\cdot\omega_x-1)
  +
  R(\omega_y)-R(\omega_x).\]
  Hence,
  \[R(\omega_y)-R(\omega_x)
  =
  (y-x)\cdot \omega_x
  +
  R(\omega_y)(1-\omega_y\cdot\omega_x).\]
  Taking absolute values, using the triangle and Cauchy--Schwarz inequalities, together with the fact that $\omega_y\cdot\omega_x\leq 1$, yields
  \[|R(\omega_y)-R(\omega_x)|
  \le|y-x|+
  R(\omega_y)\,(1-\omega_y\cdot\omega_x).\]
  Since $|\omega_y-\omega_x|^2=2(1-\omega_y\cdot\omega_x)$, under assumption~\eqref{eq:angle}, there holds
  \[1-\omega_y\cdot\omega_x
  =
  \frac12|\omega_y-\omega_x|^2
  \le
  \varepsilon|\omega_y-\omega_x|.\]
  Combining the last two estimates with the fact that $R(\omega_y)\le h_X$, we finally obtain~\eqref{eq:lip-2}.
\end{proof}

\begin{prop}[$L^\infty$-bound on the gradient of $R$] \label{pr:grad}
  Let $X$ be a bounded subset of $\R^d$ that is star-shaped with respect to a ball $B(x_0,\varrho h_X)$ for some $\varrho\in(0,\frac12]$. Let $(r,\omega)$ denote the hyperspherical coordinates system centered at $x_0$.
  Let $R:\S^{d-1}\to\R_+^*$ denote the radial representation of $\partial X$ in the latter system.
  Then, the function $R$ is almost everywhere differentiable on $\S^{d-1}$, and its gradient satisfies
  \[\|\,|\nabla R|\,\|_{L^\infty(\S^{d-1})} \le C_{\rm gra}(\varrho)h_X,\]
  where $C_{\rm gra}(\varrho)\defi\frac{1+\sqrt{3}}{2}\varrho^{-1}$.
\end{prop}

\begin{proof}
  By Lemma~\ref{le:lipschitz}, the function $R$ is locally Lipschitz on $\S^{d-1}$.
  The $(d{-}1)$-dimensional unit hypersphere $\S^{d-1}$ can be covered by a finite number of charts $\varphi_i: U_i \subset \R^{d-1} \to V_i \subset \S^{d-1}$, each of which is a bi-Lipschitz diffeomorphism on its domain.  
  For each chart, the composition 
  \[R \circ \varphi_i : U_i \subset \R^{d-1} \to \R_+^*\] 
  is Lipschitz. By the Rademacher theorem, $R \circ \varphi_i$ is differentiable almost everywhere on $U_i$. Pulling back via $\varphi_i^{-1}$, we deduce that $R$ is almost everywhere differentiable on each $V_i$, and hence almost everywhere differentiable on all of $\S^{d-1}$.

  Let $\omega \in \S^{d-1}$ be a point of differentiability of the function $R$, and let $v \in T_\omega \S^{d-1}$.  
  Consider a smooth curve $\gamma:[0,1] \to \S^{d-1}$ with 
  \[\gamma(0) = \omega, \qquad \gamma'(0) = v.\] 
  Then, the directional derivative of $R$ along $v$ at $\omega$ is given by
  \[D_v R(\omega) = \lim_{t \to 0} \frac{R(\gamma(t)) - R(\omega)}{t}.\]
  Since $\gamma$ is smooth, there holds $|\gamma(t)-\omega|\leq C_\gamma\,t$, with $C_\gamma>0$ only depending on $\gamma'$.
  Using the Lipschitz property~\eqref{eq:lip} of $R$, we infer that, for $t$ small enough,
  \[\frac{|R(\gamma(t)) - R(\omega)|}{|t|} \le L(t)\,\frac{|\gamma(t) - \omega|}{|t|},\]
  where $L(t)\defi\big(\eta(\varepsilon)\varrho^{-1}+\varepsilon\big)h_X$ with $\varepsilon=(C_\gamma/2+\epsilon)\,t$ for $\epsilon>0$.
  Let us now pass to the limit $t\to 0$. Since $\lim_{\varepsilon\to 0}\eta(\varepsilon)=\frac{1+\sqrt{3}}{2}$, there holds $L(t)\to L$ with $L=\frac{(1+\sqrt{3})}{2}\varrho^{-1}h_X$, and $\frac{|\gamma(t) - \omega|}{|t|} \to |\gamma'(0)| = |v|$.
  Therefore, it comes
  \[|D_v R(\omega)| \le L\,|v|.\]
  Since $D_v R(\omega)=\nabla R(\omega)\cdot v$, taking the maximum over all unit tangent vectors $v \in T_\omega \S^{d-1}$ yields
  \[\|\,|\nabla R|\,\|_{L^\infty(\S^{d-1})} = \esssup_{\omega \in \S^{d-1}}\,\max_{|v|=1} |D_v R(\omega)| \le L,\]
  which concludes the proof.
\end{proof}

As a direct consequence of Proposition~\ref{pr:grad}, for any set $X$ star-shaped with respect to a ball, one can define almost everywhere on $\partial X$ an outward unit normal vector, say $\mathrm{n}_{\partial X}\in\R^d$.
\begin{prop} \label{pr:geom}
  Let $X$ be a bounded subset of $\R^d$ that is star-shaped with respect to a ball $B(x_0,\varrho h_X)$ for some $\varrho\in(0,\frac12]$. Then, for almost every $x\in\partial X$,
  \[(x-x_0)\cdot \mathrm{n}_{\partial X}(x)\ge\varrho h_X.\]
\end{prop}
\begin{proof}
  Fix $x \in \partial X$ such that $\mathrm{n}_{\partial X}(x)$ is well defined. 
  For any $z \in B(x_0,\varrho h_X)$, define the path
  \[\varphi(t)\defi (1-t)z + tx , \qquad t\in[0,1].\]
  By star-shapedness, $\varphi([0,1)) \subset \mathring{X}$ and $\varphi(1)=x\in\partial X$.  
  By definition of the outward normal to $\partial X$, the vector $z-x$ thus has negative outward component. It comes
  \[(z-x)\cdot \mathrm{n}_{\partial X}(x) < 0\qquad \forall z\in B(x_0,\varrho h_X).\]
  Writing $z-x=(z-x_0)-(x-x_0)$ yields
  \[(x-x_0)\cdot \mathrm{n}_{\partial X}(x)
  > (z-x_0)\cdot \mathrm{n}_{\partial X}(x)
  \qquad \forall z\in B(x_0,\varrho h_X).\]
  Taking the supremum over $z\in B(x_0,\varrho h_X)$ and using $|\mathrm{n}_{\partial X}(x)|=1$, we obtain
  \[(x-x_0)\cdot \mathrm{n}_{\partial X}(x)
  \ge \sup_{z\in B(x_0,\varrho h_X)} (z-x_0)\cdot \mathrm{n}_{\partial X}(x)
  = \varrho h_X.\]
  This concludes the proof.
\end{proof}

\section{Main results} \label{se:main}

For any bounded set $Y\subset\R^d$, we irrespectively denote by $\|{\cdot}\|_Y$ (sometimes also $|{\cdot}|_{0,Y}$) the standard norm in $L^2(Y)$ or $L^2(Y)^d$, and by $|{\cdot}|_{1,Y}$ the standard seminorm in $H^1(Y)$. For $n\in\N$ and $m\in\{1,\ldots,d\}$, we let $\pol^n_m$ denote the linear space of $m$-variate polynomials of total degree at most $n$. We define $\pol^n(Y)$ as the linear space spanned by the restrictions to $Y$ of the polynomials in $\pol^n_d$, and we let $\pi_Y^n$ denote the $L^2(Y)$-orthogonal projector onto $\pol^n(Y)$.
In what follows, $X\subset\R^d$ denotes an open bounded set of diameter $h_X$, which is assumed to be star-shaped with respect to a ball $B(x_0, \varrho h_X)$ for some $\varrho \in (0,\frac12]$. Note that we \emph{do not} assume, in this section, and contrary to Section~\ref{se:apost}, that $X$ is polytopal.

\subsection{Multiplicative trace inequality}

We first recall (and redemonstrate) a standard result in the context of star-shaped geometries.
\begin{lem}[Multiplicative trace inequality] \label{le:tr-stand}
  For any $v\in H^1(X)$, there holds
  \begin{equation} \label{eq:tr-stand}
    \|v\|_{\partial X}^2 \leq \varrho^{-1}\big(d h_X^{-1} \|v\|_X + 2 |v|_{1, X}\big)\|v\|_X.
  \end{equation}
\end{lem}

\begin{proof}
  Let $\sigma(x)\defi\frac{x-x_0}{h_X}$. There holds $\|\sigma\|_{L^\infty(X)^d} \leq 1$, $\Div\sigma = \frac{d}{h_X}$, and $\sigma_{\mid\partial X}\cdot \mathrm{n}_{\partial X}\geq\varrho$ a.e.~on $\partial X$ by Proposition~\ref{pr:geom}. Then, for $v \in H^1(X)$,
  \begin{align*}
    \Vert v \Vert_{\partial X}^2 = \int_{\partial X} |v|^2
    &\leq \varrho^{-1}\int_{\partial X} |v|^2 \sigma_{\mid\partial X} \cdot \mathrm{n}_{\partial X} \\
    &= \varrho^{-1} \int_X \Div\left(|v|^2\sigma\right)\\
    &= \varrho^{-1} \left [ \int_X d h_X^{-1}|v|^2  + \int_X 2 v \nabla v \cdot \sigma \right] \\
    &\leq \varrho^{-1}\big(d h_X^{-1}\Vert v \Vert_X + 2 \vert v\vert_{1, X}\big)\Vert v \Vert_X.
  \end{align*}
\end{proof}

\begin{rmk}[The simplical case]
  Multiplicative trace inequalities have been extensively studied in the literature in the case when the set $X$ is a simplex. Early proofs can be traced back to Monk and S\"uli~\cite{MoSul:98} and Carstensen and Funken~\cite{CaFun:00} (see also~\cite[Lem.~3.12]{Steph:07}). The latter proofs proceed face by face, leveraging lowest-order Raviart--Thomas--N\'ed\'elec shape functions, yielding a total (i.e., for the whole boundary) multiplicative constant equal to $\frac{h_X|\partial X|}{d|X|}$. This value is precisely what is recovered from~\eqref{eq:tr-stand} in the simplicial case. As a matter of fact, the simplex $X$ is then star-shaped with respect to $B(x_0,\varrho h_X)$, where $\varrho h_X$ is equal to the inradius of $X$. The inradius being given by $\frac{d|X|}{|\partial X|}$, it comes $\varrho^{-1}=\frac{h_X|\partial X|}{d|X|}$.
\end{rmk}

\subsection{$hp$-approximation} \label{sse:hp}

In this section, we aim to prove $hp$-approximation results with completely explicit multiplicative constants, only depending on the dimension $d$ and the chunkiness parameter $\varrho$ of the (star-shaped) set $X$. We shall henceforth restrict our study to the $H^1$ setting, which will be sufficient for our a posteriori error analysis purposes. We first revisit the proof of the classical $p$-approximation result of Babu\v{s}ka and Suri~\cite[Lem.~3.1]{BaSur:87b} (cf.~also~\cite[Lem.~4.1]{BaSur:87a}). The latter result, established for arbitrary Sobolev exponents, and whose proof is based on Stein's (abstract) extension theorem for Lipschitz sets~\cite{Stein:70}, is only valid over simplices/hypercubes. Its robust extension to arbitrary star-shaped sets crucially requires making sure that the boundedness modulus of the extension operator only depends on the chunkiness parameter of the set (see~\cite[Lem.~2.3]{ADPRu:17}). In Theorem~\ref{th:p-bulk} below, building on a handcrafted $H^1$-extension operator (cf.~Proposition~\ref{pr:extension}), we prove $p$-approximation results that are fully explicit with respect to $\varrho$ (as well as $h_X$). Our $hp$-approximation results of Theorem~\ref{th:hp-bulk} are then obtained by further combining a tailored constants-preserving $p$-optimal polynomial interpolant with the Poincar\'e--Steklov inequality of Proposition~\ref{pr:poin-star}. Doing so, we follow a different strategy than the one advocated in the proofs of~\cite[Lem.~4.5]{BaSur:87a} and~\cite[Lem.~2.3]{ADPRu:17}. We believe that the latter is flawed, as it essentially hinges on the fact that the operator $\mathcal{I}_X^p$ below is a polynomial projector, which does not seem to be the case.

\begin{thm}[$p$-approximation] \label{th:p-bulk}
  Let $p \in \N$. There exists a bounded linear mapping
  \[
  \mathcal{I}_X^p : L^2(X) \longrightarrow \pol^p(X),
  \]
  satisfying, for all $v \in H^1(X)$,
  \begin{equation} \label{eq:p-bulk-l2}
    \|v - \mathcal{I}_X^p v\|_X^2
    \le \frac{\beta d}{(p + 1)^2}
    \left(C_{{\rm ext},1}(\varrho) \Vert v \Vert_X^2 + \big(1+C_{{\rm ext},1}'(\varrho)\big) h_X^2\vert v \vert_{1, X}^2 \right),
  \end{equation}
  and
  \begin{equation} \label{eq:p-bulk-h1}
    h_X^2|v - \mathcal{I}_X^p v|_{1,X}^2
    \le
    \frac{4\beta}{7}\left(C_{{\rm ext},1}(\varrho) \Vert v \Vert_X^2 + \big(1+C_{{\rm ext},1}'(\varrho)\big) h_X^2\vert v \vert_{1, X}^2 \right),
  \end{equation}
  where $\beta\defi\frac{4^{d+1}}{7^{\nicefrac{d}{2}}}$, and the constants $C_{{\rm ext},1}^{(')}(\varrho)$ are defined in Proposition~\ref{pr:extension}.
\end{thm}
\begin{proof}
  Let us consider the extension $E(v)\in H^1\big(\Box(x_0,2h_X)\big)$ of $v\in H^1(X)$ devised in Proposition~\ref{pr:extension}.
  It satisfies $E(v) \equiv 0$ in $\bar{\Box(x_0,2h_X)} \setminus \Box(x_0,\frac{3}{2} h_X)$.
  Recall the trigonometric (one-to-one) change of variables
  \[
  T : \big(-\tfrac{\pi}{2},\tfrac{\pi}{2}\big)^d \longrightarrow \Box(x_0,2 h_X),
  \qquad
  T(\xi) = x \defi x_0+2 h_X\bigl(\sin \xi_1, \dots, \sin \xi_d\bigr),
  \]
  defined in Lemma~\ref{le:tri-cov} (set $\delta\defi h_X$).
  The map $T$ can be extended as a function in $H^1_{\rm per}\big((-\pi,\pi)^d\big)$ by symmetry with respect to the hyperplanes $\xi_j = \pm\frac{\pi}{2}$ for $j\in\{1,\ldots,d\}$. We may then define
  \[V\defi E(v)\circ T:\R^d\to\R.\]
  The function $V$ has the following properties:
  \begin{enumerate}
    \item V is $(2\pi)^d$-periodic;
    \item $V$ is symmetric with respect to the hyperplanes $\xi_j =\pm \frac{\pi}{2}$ for $j\in\{1,\ldots,d\}$;
    \item $V\in H^1_{\rm per}\big((-\pi,\pi)^d\big)$.
  \end{enumerate}
  Let $\til{\Box}\defi T^{-1}\big(\Box(x_0,\tfrac{3}{2} h_X)\big)\subset\subset\big(-\tfrac{\pi}{2},\tfrac{\pi}{2}\big)^d$. Since $\mathrm{Supp}(E(v))\subseteq\bar{\Box(x_0,\frac{3}{2} h_X)}$, $\mathrm{Supp}(V_{\mid(-\pi/2,\pi/2)^d})\subseteq\bar{\til{\Box}}$.
  
  For any function $W\in H^1_{\rm per}\big((-\pi,\pi)^d\big)$ that is symmetric with respect to the hyperplanes $\xi_j = \pm\frac{\pi}{2}$ for $j\in\{1,\ldots,d\}$, there holds, for $\ell\in\{0,1\}$,
  \begin{equation} \label{eq:W.bnd}
    |W|_{\ell,\til{\Box}}^2\leq |W|_{\ell,(-\pi/2,\pi/2)^d}^2=\frac{1}{2}\,|W|_{\ell,(-\pi,\pi)^d}^2.
  \end{equation}
  Whenever $\mathrm{Supp}(W_{\mid(-\pi/2,\pi/2)^d})\subseteq\bar{\til{\Box}}$, the inequality~\eqref{eq:W.bnd} becomes an identity. This is in particular the case for $V$, for which, leveraging in turn~\eqref{eq:tri-cov-l2} and~\eqref{eq:tri-cov-h1}, we infer
  \begin{equation} \label{eq:equiv-l2}
    h_X^d\|V\|_{(-\pi,\pi)^d}^2\leq\frac{2^{d+1}}{7^{\nicefrac{d}{2}}}\|E(v)\|_{\Box(x_0,2h_X)}^2,
  \end{equation}
  \begin{equation} \label{eq:equiv-h1}
    h_X^{d-2}|V|_{1,(-\pi,\pi)^d}^2\leq\frac{2^{d+3}}{7^{\nicefrac{d}{2}}}|E(v)|_{1,\Box(x_0,2h_X)}^2,
  \end{equation}
  where we have further invoked the fact that $\mathrm{Supp}(E(v))\subseteq\bar{\Box(x_0,\frac{3}{2} h_X)}$.
	
  Since $V\in L^2_{\rm per}\big((-\pi,\pi)^d\big)$, we can expand $V$ into its Fourier series
  \[
  V(\xi)
  =
  \sum_{k\in\Z^d}
  c_k e^{i k\cdot\xi},
  \]
  and then define the truncated series
  \[
  V_p(\xi)
  \defi
  \sum_{k\in\Z^d,\,|k|_{l^1}\leq p}
  c_k e^{i k\cdot\xi}.
  \]
 
  Since $V$ is symmetric with respect to the hyperplanes $\xi_j=\pm\frac{\pi}{2}$ for $j\in\{1,\ldots,d\}$, by a combination of Lemmas~\ref{le:tri-sym} and~\ref{le:tri-dec}, we infer that
  \[V_p \in
  \spa\Big\{\prod_{j=1}^d\sin(\xi_j)^{\ell_j}
  :\;
  \ell\in\N^d,\,|\ell|_{l^1}\leq p
  \Big\}.\]
  We may then define $\mathcal{I}^p_Xv\defi [V_p\circ T^{-1}]_{\mid X}$.
  There holds $\mathcal{I}^p_Xv\in\pol^p(X)$.

  Let us first prove that the linear mapping $\mathcal{I}^p_X:L^2(X)\to\pol^p(X)$ is bounded. Remark that the function $V_p\in H^1_{\rm per}\big((-\pi,\pi)^d\big)$ is symmetric with respect to the hyperplanes $\xi_j = \pm\frac{\pi}{2}$ for $j\in\{1,\ldots,d\}$. However, $\mathrm{Supp}(V_{p\mid(-\pi/2,\pi/2)^d})\not\subseteq\bar{\til{\Box}}$. We have
  \begin{align*}
    \|\mathcal{I}^p_Xv\|_X^2=\|V_p\circ T^{-1}\|_X^2\leq\|V_p\circ T^{-1}\|_{\Box(x_0,\frac32 h_X)}^2&\underset{\eqref{eq:tri-cov-l2}}{\leq} 2^dh_X^d\|V_p\|_{\til{\Box}}^2\\
    &\,\underset{\eqref{eq:W.bnd}}{\leq}2^{d-1}h_X^d\|V_p\|_{(-\pi,\pi)^d}^2\leq2^{d-1}h_X^d\|V\|_{(-\pi,\pi)^d}^2\\
    &\,\underset{\eqref{eq:equiv-l2}}{\leq}\frac{\beta}{4}\|E(v)\|_{\Box(x_0,2 h_X)}^2\\
    &\underset{\eqref{eq:ext-l2}}{\leq}\frac{\beta}{4}\big(1+C_{{\rm ext},0}(\varrho)\big)\|v\|_X^2,
  \end{align*}
  where $C_{{\rm ext},0}(\varrho)$ is defined in Proposition~\ref{pr:extension}. This proves the boundedness of $\mathcal{I}^p_X$.
  
  Let us now prove the $L^2$-norm and $H^1$-seminorm $p$-approximation results. By Parseval's identity,
  \[
  \vert V\vert_{1,(-\pi,\pi)^d}^2
  = (2\pi)^d
  \sum_{k\in\Z^d}
  |k|^2|c_k|^2.
  \]
  There holds
  \begin{align*}
    \|V - V_p\|_{(-\pi,\pi)^d}^2
    &=(2\pi)^d
    \sum_{k\in\Z^d,\,|k|_{l^1}>p}
    |c_k|^2 \\
    &\le
    \frac{d(2\pi)^d}{(p+1)^2}
    \sum_{k\in\Z^d,\,|k|_{l^1}>p}
    |k|^2|c_k|^2
    \le
    \frac{d}{(p+1)^2}
    \vert V\vert_{1,(-\pi,\pi)^d}^2.
  \end{align*}
  Now, since $[V\circ T^{-1}]_{\mid X}=E(v)_{\mid X}=v$ and $[V_p\circ T^{-1}]_{\mid X}=\mathcal{I}^p_Xv$, we have
  \begin{align*}
    \|v-\mathcal{I}^p_Xv\|_X^2\leq\|(V-V_p)\circ T^{-1}\|_{\Box(x_0,\frac{3}{2}h_X)}^2&\underset{\eqref{eq:tri-cov-l2}}{\leq} 2^dh_X^d\|V-V_p\|_{\til{\Box}}^2\\
    &\,\underset{\eqref{eq:W.bnd}}{\leq} 2^{d-1}h_X^d\|V-V_p\|_{(-\pi,\pi)^d}^2.
  \end{align*}
  Combining the last two estimates with~\eqref{eq:equiv-h1}, we then infer
  \[\|v-\mathcal{I}^p_Xv\|_X^2\leq\beta d\left(\frac{h_X}{p+1}\right)^2|E(v)|_{1,\Box(x_0,2h_X)}^2.\]
  The conclusion follows invoking~\eqref{eq:ext-h1}.
  We also have
  \begin{align*}
    h_X^2|v-\mathcal{I}^p_Xv|_{1,X}^2&\underset{\eqref{eq:tri-cov-h1}}{\leq} \frac{2^{d+2}}{7}h_X^d|V-V_p|_{1,\til{\Box}}^2\\
    &\,\underset{\eqref{eq:W.bnd}}{\leq} \frac{2^{d+1}}{7}h_X^d|V-V_p|_{1,(-\pi,\pi)^d}^2\leq\frac{2^{d+1}}{7}h_X^d|V|_{1,(-\pi,\pi)^d}^2,
  \end{align*}
  which, by~\eqref{eq:equiv-h1}, yields
  \[h_X^2|v-\mathcal{I}^p_Xv|_{1,X}^2\leq\frac{4\beta}{7}h_X^2|E(v)|_{1,\Box(x_0,2h_X)}^2,\]
  and the conclusion again follows from~\eqref{eq:ext-h1}. This concludes the proof.
\end{proof}

\begin{cor}[Boundary $p$-approximation] \label{co:p-trace}
  Under the assumptions of Theorem~\ref{th:p-bulk}, the following boundary estimate holds true:
  \begin{equation} \label{eq:p-trace}
    h_X\|v - \mathcal{I}_X^p v\|_{\partial X}^2
    \le \frac{C_\partial(p)}{p+1}\varrho^{-1}\left(C_{{\rm ext},1}(\varrho) \Vert v \Vert_X^2 + \big(1+C_{{\rm ext},1}'(\varrho)\big) h_X^2\vert v \vert_{1, X}^2 \right),
  \end{equation}
  where $C_\partial(p)\defi\beta\left (\frac{d^2}{p+1} + 4\sqrt{\frac{d}{7}}\right)$ is $p$-uniformly bounded above and below.
\end{cor}
\begin{proof}
  We simply combine the multiplicative trace inequality from Lemma~\ref{le:tr-stand} applied to $(v-\mathcal{I}^p_Xv)$ with the $L^2$-norm and $H^1$-seminorm $p$-approximation results from Theorem~\ref{th:p-bulk}.
\end{proof}

We now establish a Poincar\'e--Steklov inequality on star-shaped sets. To do so, we leverage the radial (anisotropic) dilation map from Lemma~\ref{le:radial}, which enables us to pass from the ball $B(x_0,\varrho h_X)$ to $X$.

\begin{lem}[Poincar\'e--Steklov inequality on the ball] \label{le:poin-ball}
  Let $\delta>0$. For all $v\in H^1(B(x_0,\delta))$, there holds
  \[
  \left\|v-\frac{1}{|B(x_0,\delta)|}\int_{B(x_0,\delta)}v(x)\,\d x\right\|_{B(x_0,\delta)}
  \le
  \frac{\delta}{\sqrt{\mu_2}}\,|v|_{1, B(x_0,\delta)},
  \]
  where $\mu_2=[j'_{\nicefrac{d}{2},1}]^2$ ($j'_{\nicefrac{d}{2},1}$ denotes the first zero of $J'_{\nicefrac{d}{2}}$, the derivative of the Bessel function of order $\nicefrac{d}{2}$).
\end{lem}
\begin{proof}
  Let $\mu_2$ denote the second Neumann eigenvalue of the Laplacian on $B(x_0,1)$, i.e., the smallest positive value $\mu$ such that there exists $\hat{u}\not\equiv 0$ satisfying
  \[
  \begin{cases}
    -\Delta \hat{u} = \mu \hat{u} & \text{in } B(x_0,1),\\[0.2em]
    \;\;\displaystyle \frac{\partial \hat{u}}{\partial n} = 0 & \text{on } \partial B(x_0,1).
  \end{cases}
  \]
  By~\cite[Thm.~7.1.1]{Henro:06}, there holds $\mu_2=[j'_{\nicefrac{d}{2},1}]^2$.
  Let $\hat{v}(y)\defi v(\delta y)$. Then, $\hat{v}\in H^1\big(B(x_0,1)\big)$ and, by the very definition of $\mu_2$, there holds
  \[
  \left\|\hat{v}-\frac{1}{|B(x_0,1)|}\int_{B(x_0,1)}\hat{v}(y)\,\d y\right\|_{B(x_0,1)}^2
  \le
  \frac{1}{\mu_2}\,|\hat{v}|_{1, B(x_0,1)}^2.
  \]
  Since
  \[\frac{1}{|B(x_0,1)|}\int_{B(x_0,1)}\hat{v}(y)\,\d y=\frac{1}{|B(x_0,\delta)|}\int_{B(x_0,\delta)}v(x)\,\d x,\]
  and the transformation at hand is a simple isotropic dilation, a scaling argument readily yields the desired inequality on $B(x_0,\delta)$.
\end{proof}

\begin{rmk}[On the optimal value of the Poincar\'e constant]
  For a general convex domain of diameter $h_X$, the optimal $C_{\rm PS}$ such that $\|v-\pi^0_Xv\|_X\leq C_{\rm PS}h_X|v|_{1,X}$ for all $v\in H^1(X)$ is $C_{\rm PS}=1/\pi$~\cite{PaWei:60,Beben:03}.
  Note that $1/\pi$ is the optimal constant for one-dimensional sets, and that for $d$-dimensional sets this same constant is approached from below when considering thin bricks resembling a segment.
  In comparison, on the ball of radius $\delta$ (so that $h_X=2\delta$), by Lemma~\ref{le:poin-ball}, the optimal value of $C_{\rm PS}$ is given by $C_{\rm PS}=1/(2\sqrt{\mu_2})$.
  In dimension $d=2$, we obtain the improved value $C_{\rm PS} \simeq 1/3.6824$, whereas in dimension $d=3$, we find $C_{\rm PS} \simeq 1/4.921$.
\end{rmk}

\begin{prop}[Poincar\'e--Steklov inequality over star-shaped sets] \label{pr:poin-star}
  For all $v\in H^1(X)$, there holds
  \begin{equation} \label{eq:poin-star}
    \Vert v - \pi^0_Xv\Vert_X \leq C_{\rm PS}(\varrho) h_X \vert v \vert_{1, X},
  \end{equation}
  with $C_{\rm PS}^2(\varrho)\defi\frac{d+C_{\rm gra}^2(\varrho)}{\varrho^d\mu_2}$, where $C_{\rm gra}(\varrho)$ is defined in Proposition~\ref{pr:grad} and $\mu_2$'s value given in Lemma~\ref{le:poin-ball}.
\end{prop}
\begin{proof}
  Recall the radial (one-to-one) change of variables
  \[
  \Psi: B(x_0,\varrho h_X) \to X, \qquad\qquad \Psi(t\omega) \defi \frac{t}{\varrho h_X} R(\omega)\, \omega, \quad t\in(0,\varrho h_X),\ \omega\in \S^{d-1},
  \]
  defined in Lemma~\ref{le:radial}.
  There holds $V\defi v\circ\Psi\in H^1\big(B(x_0,\varrho h_X)\big)$.
  We begin by remarking that
  \[\Vert v - \pi^0_Xv\Vert_X = \min_{c \in \R} \Vert v - c\Vert_X \leq \left\Vert v - \frac{1}{|B(x_0,\varrho h_X)|} \int_{B(x_0,\varrho h_X)} V(y)\,\d y\right\Vert_X.\]
  Since, for any $z\in\pol^0(X)$, $Z\defi z\circ\Psi$ satisfies $Z\equiv z$ on $B(x_0,\varrho h_X)$, leveraging~\eqref{eq:radial}, we then infer
  \begin{equation*}
    \Vert v - \pi^0_Xv\Vert_X^2\leq \varrho^{-d} 
    \left\Vert V - \frac{1}{|B(x_0,\varrho h_X)|} \int_{B(x_0,\varrho h_X)} V(y)\,\d y\right\Vert_{B(x_0, \varrho h_X)}^2.
  \end{equation*}
  An application of Lemma~\ref{le:poin-ball} (set $\delta\defi\varrho h_X$) and of~\eqref{eq:radial} finally yields
  \begin{equation*}
    \Vert v - \pi^0_Xv\Vert_X^2\leq \varrho^{-d} \frac{(\varrho h_X)^2}{\mu_2} \vert V \vert_{1, B(x_0, \varrho h_X)}^2
    \leq \varrho^{-d} \frac{(\varrho h_X)^2}{\mu_2} \frac{d+C_{\rm gra}^2(\varrho)}{\varrho^2} \vert v \vert_{1, X}^2.
  \end{equation*}
\end{proof}
\noindent
Of course, when the set $X$ is convex, one may replace the constant $C_{\rm PS}(\varrho)$ in Proposition~\ref{pr:poin-star} by $1/\pi$.

We are now ready to establish $hp$-approximation estimates. For any $v\in H^1(X)$, set $\bar{v}\defi v - \pi^0_Xv$. We define, for any $p\in\N$, the bounded linear mapping $\mathcal{J}^p_X:L^2(X)\to\pol^p(X)$ such that
\[\mathcal{J}^p_Xv\defi\pi^0_Xv+\mathcal{I}^p_X\bar{v}.\]
Notice that, crucially, the mapping $\mathcal{J}^p_X$ preserves constants.

\begin{thm}[$hp$-approximation] \label{th:hp-bulk}
  Let $p \in \N$. For any $v \in H^1(X)$, there holds
  \begin{equation} \label{eq:hp-bulk-l2}
    \Vert v - \mathcal{J}_X^p v\Vert_{X} \leq\sqrt{\beta d}C_\star^{\frac12}(\varrho)\frac{h_X}{p + 1} \vert v \vert_{1, X},
  \end{equation}
  and
  \begin{equation} \label{eq:hp-bulk-h1}
    |v - \mathcal{J}_X^p v|_{1,X} \leq\sqrt{\frac{4\beta}{7}}C_{\star}^{\frac12}(\varrho)\vert v \vert_{1, X},
  \end{equation}
  where $\beta\defi\frac{4^{d+1}}{7^{\nicefrac{d}{2}}}$ and $C_\star(\varrho)\defi\big(C_{{\rm ext},1}(\varrho)C_{\rm PS}^2(\varrho)+\big(1+C_{{\rm ext},1}'(\varrho)\big)\big)$, with constants $C_{{\rm ext},1}^{(')}(\varrho)$ and $C_{\rm PS}(\varrho)$ respectively defined in Propositions~\ref{pr:extension} and~\ref{pr:poin-star}.
\end{thm}
\begin{proof}
  The proof of both results hinges on (i) the identity $v-\mathcal{J}^p_Xv=\bar{v} - \mathcal{I}_X^p \bar{v}$, on (ii) the $p$-approximation results of Theorem~\ref{th:p-bulk}, and on (iii) the Poincar\'e--Steklov inequality over star-shaped sets of Proposition~\ref{pr:poin-star}.
  For~\eqref{eq:hp-bulk-l2}, the starting point is~\eqref{eq:p-bulk-l2}. We infer
  \begin{equation*}
    \Vert v-\mathcal{J}^p_Xv\Vert_X^2
    = \Vert \bar{v} - \mathcal{I}_X^p \bar{v}\Vert_X^2
    \leq \frac{\beta d}{(p + 1)^2}
    \left(C_{{\rm ext},1}(\varrho) \Vert v - \pi^0_Xv \Vert_X^2 + \big(1+C_{{\rm ext},1}'(\varrho)\big) h_X^2\vert v \vert_{1, X}^2 \right).
  \end{equation*}
  For~\eqref{eq:hp-bulk-h1}, the starting point is~\eqref{eq:p-bulk-h1}. It comes
  \begin{equation*}
    |v-\mathcal{J}^p_Xv|_{1,X}^2
    = | \bar{v} - \mathcal{I}_X^p \bar{v}|_{1,X}^2
    \leq \frac{4\beta}{7}h_X^{-2}
    \left(C_{{\rm ext},1}(\varrho) \Vert v - \pi^0_Xv \Vert_X^2 + \big(1+C_{{\rm ext},1}'(\varrho)\big) h_X^2\vert v \vert_{1, X}^2 \right).
  \end{equation*}
  The conclusion then readily follows from~\eqref{eq:poin-star}.
\end{proof}

\begin{cor}[Boundary $hp$-approximation] \label{co:hp-trace}
  Under the assumptions of Theorem~\ref{th:hp-bulk}, the boundary estimate below holds true:
  \begin{equation} \label{eq:hp-trace}
    \|v - \mathcal{J}_X^p v\|_{\partial X}
    \le C_\partial^{\frac12}(p)\sqrt{\frac{C_\star(\varrho)}{\varrho}}\left(\frac{h_X}{p+1}\right)^{\nicefrac12}\vert v \vert_{1, X},
  \end{equation}
  where $C_\partial(p)$ (which is $p$-uniformly bounded above and below) and $C_\star(\varrho)$ are respectively defined in Corollary~\ref{co:p-trace} and Theorem~\ref{th:hp-bulk}.
\end{cor}
\begin{proof}
  We leverage again the identity $v-\mathcal{J}^p_Xv=\bar{v} - \mathcal{I}_X^p \bar{v}$, combined this time with Corollary~\ref{co:p-trace} (and still Proposition~\ref{pr:poin-star}). The result easily follows from~\eqref{eq:p-trace} and~\eqref{eq:poin-star}.
\end{proof}

\subsection{$L^2$-projectors} \label{sse:l2}

The following theorem generalizes~\cite[Thm.~1.1]{MelWu:14}, valid on simplices, to star-shaped sets.
\begin{thm}[Boundary stability for $L^2$-projections] \label{th:tr-proj}
  Let $p \in \N^*$ and $v \in H^1(X)$. For any $\varepsilon \in (0, \varrho)$, there holds
  \begin{equation*}
    (1 - \varrho^{-1} \varepsilon) \Vert \pi_X^p v \Vert_{\partial X}^2 \leq \varrho^{-1} \left [ d h_X^{-1} \left ( (\varrho \varepsilon)^{-1} \Vert v \Vert_X^2 - \Vert \pi_X^p v \Vert_X^2 \right) + 2 \big(1 + (\varrho \varepsilon)^{-1}\big) \vert v \vert_{1, X} \Vert v \Vert_X \right ].
  \end{equation*}
\end{thm}

\begin{proof}
  As in the proof of Lemma~\ref{le:tr-stand}, we introduce the field $\sigma(x) \defi\frac{x-x_0}{h_X}$, and recall that
  $\|\sigma\|_{L^\infty(X)^d} \leq 1$, $\Div\sigma = \frac{d}{h_X}$,
  and $\sigma_{\mid\partial X}\cdot \mathrm{n}_{\partial X}\geq\varrho$
  a.e.~on $\partial X$. Here, additionally, we crucially note that $\sigma\in \pol^1(X)^d$.
  Then, for $v \in H^1(X)$,
  \begin{align*}
    \Vert \pi_X^p v \Vert_{\partial X}^2 &= \int_{\partial X} \vert \pi_X^p v\vert^2 \\
    &\leq \varrho^{-1} \int_{\partial X} \vert \pi_X^p v\vert^2 \sigma_{\mid\partial X}\cdot \mathrm{n}_{\partial X} \\
    &= \varrho^{-1} \int_X \Div\left ( \vert \pi_X^p v \vert^2 \sigma \right) \\
    &= \varrho^{-1} \Big[\int_X d h_X^{-1} \vert \pi_X^p v \vert^2 + \int_X 2\pi_X^p v \underbrace{\nabla \pi_X^p v \cdot \sigma}_{\in \pol^p(X)} \Big]\\
    &= d(\varrho h_X)^{-1} \Vert \pi_X^p v \Vert_X^2 + 2\varrho^{-1} \int_X v \,\sigma\cdot\nabla \pi_X^p v \\
    &= d(\varrho h_X)^{-1}\Vert \pi_X^p v \Vert_X^2 - 2\varrho^{-1} \int_X \Div(v \sigma) \pi_X^p v + 2\varrho^{-1} \int_{\partial X} (\pi_X^p v \, v)\,( \sigma_{\mid\partial X} \cdot \mathrm{n}_{\partial X}).
  \end{align*}
  Expanding the second term and estimating the third one yields
  \begin{align*}
    \Vert \pi_X^p v \Vert_{\partial X}^2 &\leq d(\varrho h_X)^{-1}\Vert \pi_X^p v \Vert_X^2 - 2d(\varrho h_X)^{-1} \Vert \pi_X^p v \Vert_X^2 - 2\varrho^{-1} \int_X \pi_X^p v\,\sigma \cdot \nabla v \\
    &\qquad + 2\varrho^{-1} \int_{\partial X} \vert \pi_X^p v \vert \ \vert v \vert \\
    &= -d(\varrho h_X)^{-1} \Vert \pi_X^p v \Vert_X^2 - 2\varrho^{-1} \int_X \pi_X^p v\,\sigma \cdot \nabla v + 2\varrho^{-1} \int_{\partial X} \vert \pi_X^p v \vert \ \vert v \vert.   
  \end{align*}
  Let $\varepsilon \in (0, \varrho)$. On the one hand, using both Young and Cauchy--Schwarz inequalities, we get 
  \[2\int_{\partial X}\vert \pi_X^p v \vert \ \vert v \vert \leq \varepsilon^{-1} \Vert v \Vert_{\partial X}^2 + \varepsilon\Vert \pi_X^p v \Vert_{\partial X}^2.\]
  On the other hand, by Lemma~\ref{le:tr-stand}, there holds 
  \[\Vert v \Vert_{\partial X}^2 \leq \varrho^{-1} \left ( d h_X^{-1} \Vert v\Vert_X + 2 \vert v \vert_{1, X} \right) \Vert v \Vert_X.\]
  Therefore, further leveraging that $\|\pi^p_Xv\|_X\leq\|v\|_X$, it comes 
  \[(1 - \varrho^{-1} \varepsilon) \Vert \pi_X^p v \Vert_{\partial X}^2 \leq \varrho^{-1} \left [ d h_X^{-1} \left ( (\varrho \varepsilon)^{-1} \Vert v \Vert_X^2 - \Vert \pi_X^p v \Vert_X^2 \right) + 2 \big(1 + (\varrho \varepsilon)^{-1}\big) \vert v \vert_{1, X} \Vert v \Vert_X \right ].\]
\end{proof}

\begin{rmk}[Optimality in $\varepsilon$]
  In the boundary stability result of Theorem~\ref{th:tr-proj}, it is reasonable to try and minimize the multiplicative constant in front of the cross-term $\vert v \vert_{1, X} \Vert v \Vert_X$. As a matter of fact, this cross-term will be responsible, in the boundary $hp$-approximation result~\eqref{eq:pf-trace} of Theorem~\ref{th:poin-frie}, for the least favorable dependency on the polynomial degree $p$. Minimizing the function 
  \begin{equation*}
    \varphi: \varepsilon \mapsto
    \frac{1 + (\varrho\varepsilon)^{-1}}{1-\varrho^{-1}\varepsilon}
    =
    \frac{\varrho\varepsilon+1}{\varrho\varepsilon-\varepsilon^2}
  \end{equation*}
  for $\varepsilon \in (0, \varrho)$ yields the optimal inequality.
  Let us set $\langle\varrho^2\rangle\defi\sqrt{1+\varrho^2}-1$.
  The minimum is reached for $\bar{\varepsilon} = \varrho^{-1} \langle\varrho^2\rangle$, for which $\varphi(\bar{\varepsilon})=\frac{\varrho^2}{\langle\varrho^2\rangle^2}$.
  Hence, setting $C_{\rm sta}(\varrho)\defi\frac{\varrho}{\langle\varrho^2\rangle^2}$, for any $v \in H^1(X)$, the following inequality holds true:
  \begin{equation} \label{eq:tr-proj.opt}
    \Vert \pi_X^p v\Vert_{\partial X}^2 \leq  C_{\rm sta}(\varrho) \left ( \frac{d h_X^{-1}}{1+\langle\varrho^2\rangle} \Vert v \Vert_X + 2 \vert v \vert_{1, X} \right)\Vert v \Vert_X.
  \end{equation}
  For small values of $\varrho$, the multiplicative constant $C_{\rm sta}(\varrho)$ behaves like $4\varrho^{-3}$. This is to be compared with $\varrho^{-1}$ in the case without projection (cf.~Lemma~\ref{le:tr-stand}).
\end{rmk}

\begin{rmk}[Case $p=0$] \label{re:pz.bnd.sta}
  The case $p=0$, which is excluded from Theorem~\ref{th:tr-proj}, is actually trivial, because of the fact that $\pi^0_Xv=\frac{1}{|X|}\int_Xv$. There holds
  \[\|\pi^0_Xv\|_{\partial X}^2=\frac{|\partial X|}{|X|}\|\pi^0_Xv\|_X^2\leq\frac{|\partial X|}{|X|}\|v\|_X^2\leq \varrho^{-1}dh_X^{-1}\|v\|_X^2,\]
  where the last inequality follows from $|\partial X|=\int_{\partial X}1\leq\varrho^{-1}\int_{\partial X}\sigma_{\mid\partial X}\cdot \mathrm{n}_{\partial X}=\varrho^{-1}dh_X^{-1}\int_X1=\varrho^{-1}dh_X^{-1}|X|$.
\end{rmk}

We are now in position to prove our $hp$-approximation estimates for $L^2$-projectors.
In Theorem~\ref{th:poin-frie} below, the $hp$-approximation result~\eqref{eq:pf-bulk} generalizes~\cite[Thm.~2.3 ($\sigma=1$)]{CaQua:82} valid for tensor-product polynomials on parallelotopes. In turn, the boundary result~\eqref{eq:pf-trace} generalizes~\cite[Lem.~3.9 ($s=1$)]{HSSul:02} and~\cite[Thm.~4.1]{Chern:12}, respectively valid on parallelotopes and simplices.
\begin{thm}[$hp$-approximation for $L^2$-projections] \label{th:poin-frie}
  Let $p \in \N^*$. For any $v \in H^1(X)$, there holds
  \begin{equation} \label{eq:pf-bulk}
    \Vert v - \pi_X^p v\Vert_{X} \leq C_{\mathrm{PF}}(\varrho)\frac{h_X}{p + 1} \vert v \vert_{1, X},
  \end{equation}
  where $C_{\mathrm{PF}}^2(\varrho)\defi\beta d\,C_\star(\varrho)$, and
  \begin{equation} \label{eq:pf-trace}
    \Vert v - \pi_X^p v\Vert_{\partial X} \leq C_{\mathrm{PF}}^\partial(p, \varrho)\left(\frac{h_X}{p+1}\right)^{\nicefrac12}\vert v \vert_{1, X},
  \end{equation}
  where $[C_{\mathrm{PF}}^\partial]^2(p, \varrho)\defi 2\beta C_\star(\varrho)\left[\left(\varrho^{-1}+\frac{C_{\rm sta}(\varrho)}{1+\langle\varrho^2\rangle}\right)\frac{d^2}{p+1}+4\sqrt{\frac{d}{7}}\left(\varrho^{-1}+C_{\rm sta}(\varrho)\right)\right]$ is $p$-uniformly bounded above and below, $\beta$ and $C_\star(\varrho)$ are defined in Theorem~\ref{th:hp-bulk}, and $\langle\varrho^2\rangle\defi\sqrt{1+\varrho^2}-1$, $C_{\rm sta}(\varrho)\defi\frac{\varrho}{\langle\varrho^2\rangle^2}$.
\end{thm}
\begin{proof}
  The estimate~\eqref{eq:pf-bulk} directly follows from Theorem~\ref{th:hp-bulk} and the optimality of the $L^2$-projector. There holds
  \[\Vert v - \pi_X^p v\Vert_{X}= \min_{q \in \pol^p(X)} \Vert v - q\Vert_{X}\leq\Vert v-\mathcal{J}^p_Xv\Vert_X,\]
  and the conclusion falls applying~\eqref{eq:hp-bulk-l2}.

  Let us turn to proving~\eqref{eq:pf-trace}. First, remark that
  \begin{equation} \label{eq:split}
    \Vert v - \pi_X^p v\Vert_{\partial X}^2 = \Vert (v - \mathcal{J}^p_Xv) -\pi_X^p(v-\mathcal{J}^p_Xv)\Vert_{\partial X}^2 \leq 2\Vert v- \mathcal{J}_X^p v\Vert_{\partial X}^2 + 2\Vert\pi_X^p\big(v - \mathcal{J}_X^p v\big)\Vert_{\partial X}^2. 
  \end{equation}
  The first addend in the right-hand side of~\eqref{eq:split} is estimated using Corollary~\ref{co:hp-trace}. From~\eqref{eq:hp-trace}, it comes
  \begin{equation} \label{eq:T1}
    \Vert v- \mathcal{J}_X^p v\Vert_{\partial X}^2\leq \beta\frac{C_\star(\varrho)}{\varrho}\left (\frac{d^2}{p+1} + 4\sqrt{\frac{d}{7}}\right)\frac{h_X}{p+1}\vert v \vert_{1, X}^2.
  \end{equation}
  To estimate the second addend, we first invoke Theorem~\ref{th:tr-proj} (more precisely, we use the boundary stability result~\eqref{eq:tr-proj.opt}). We obtain
  \begin{equation*}
    \Vert\pi_X^p\big(v - \mathcal{J}_X^p v\big)\Vert_{\partial X}^2\leq C_{\rm sta}(\varrho) \left ( \frac{d h_X^{-1}}{1+\langle\varrho^2\rangle} \Vert v - \mathcal{J}_X^p v \Vert_X + 2 \vert v - \mathcal{J}_X^p v \vert_{1, X} \right)\Vert v - \mathcal{J}_X^p v \Vert_X.
  \end{equation*}
  In turn, leveraging the $hp$-approximation results from Theorem~\ref{th:hp-bulk}, we infer
  \begin{equation} \label{eq:T2}
    \Vert\pi_X^p\big(v - \mathcal{J}_X^p v\big)\Vert_{\partial X}^2\leq \beta\, C_\star(\varrho)C_{\rm sta}(\varrho)\left(\frac{d^2}{1+\langle\varrho^2\rangle}\frac{1}{p+1}+4\sqrt{\frac{d}{7}}\right)\frac{h_X}{p+1}\vert v \vert_{1, X}^2.
  \end{equation}
  Plugging the estimates~\eqref{eq:T1} and~\eqref{eq:T2} into~\eqref{eq:split} eventually provides the result.
\end{proof}

\begin{rmk}[Case $p=0$] \label{re:pz.pf}
  In the case $p=0$, which is excluded from Theorem~\ref{th:poin-frie}, the bulk estimate~\eqref{eq:pf-bulk} remains valid as it is, and a boundary estimate in the vein of~\eqref{eq:pf-trace} could also be derived (slightly modifying the treatment of the second term in the rhs of~\eqref{eq:split} so as to leverage the improved estimate from Remark~\ref{re:pz.bnd.sta}). However, in both cases, the outcome is suboptimal. In the first case, one should better invoke the Poincar\'e--Steklov inequality of Proposition~\ref{pr:poin-star}. In the second, combining the multiplicative trace inequality of Lemma~\ref{le:tr-stand} with Proposition~\ref{pr:poin-star}, one can actually prove that
  \[\Vert v - \pi_X^0 v\Vert_{\partial X}\leq C_{\rm PF}^\partial(\varrho) h_X^{\nicefrac12}|v|_{1,X},\]
  with $[C_{\rm PF}^\partial]^2(\varrho)\defi\frac{dC_{\rm PS}^2(\varrho)+2C_{\rm PS}(\varrho)}{\varrho}$.
\end{rmk}

\subsection{Inverse inequalities} \label{sse:inv}

We begin by stating the following result, proved in~\cite[Thm.~38]{Sadik:10}.
\begin{lem}[Markov--Bernstein--Jacobi inequality] \label{le:sadik}
  Let $p\in\N^*$ and $a, b \geq 0$. For any $z \in \pol^p((-1, 1))$, there holds
  \[\int_{-1}^1 z'(t)^2 (1-t)^a(1+t)^b \d t \leq  C(p,a, b)\,p^4\int_{-1}^1 z(t)^2 (1-t)^a (1+t)^b \d t,\]
  with $C(p,a, b) \defi \frac{a + b + 2}{8(a + 1)(b + 1)}\left(1+\frac{1}{p}\right)\left(1+\frac{a + b + 1}{p}\right)\left(1+\frac{a + b + 2}{p}\right)$ $p$-uniformly bounded above and below.
\end{lem}

\noindent
To demonstrate the inverse inequality of Theorem~\ref{th:inv}, we will need to use Lemma~\ref{le:sadik} for $a=0$ and $b=d-1$, and on one-dimensional intervals of the form $(0,R)$ for some $R>0$. Adapting Lemma~\ref{le:sadik} to this particular setting is the purpose of the following corollary.

\begin{cor}[Weighted Markov--Bernstein inequality] \label{co:markov}
  Let $p\in\N^*$, $R>0$. For any $z \in \pol^p((0, R))$, there holds
  \[
  \int_0^R z'(r)^2 \, r^{d-1} \, \d r
  \;\leq\; C_{\rm MB}^2(p) \frac{p^4}{R^2}
  \int_0^R z(r)^2 \, r^{d-1} \, \d r,
  \]
  where $C_{\rm MB}^2(p) \defi \frac{d+1}{2d}
  \left(1 + \frac{1}{p}\right)
  \left(1 + \frac{d}{p}\right)
  \left(1 + \frac{d+1}{p}\right)$ is $p$-uniformly bounded above and below.
\end{cor}
\begin{proof}
  For a choice $a=0$ and $b=d-1$, the inverse inequality of Lemma~\ref{le:sadik} writes
  \[\int_{-1}^1 \xi'(t)^2 (1+t)^{d-1} \d t \leq  C(p,0, d-1)\,p^4\int_{-1}^1 \xi(t)^2 (1+t)^{d-1} \d t,\]
  where $C(p,0,d-1)=\frac{d+1}{8d}\left(1+\frac{1}{p}\right)\left(1+\frac{d}{p}\right)\left(1+\frac{d + 1}{p}\right)$.
  We perform, for $t\in (-1,1)$, the bijective change of variable $r\defi\frac{R}{2}(t+1)\in(0,R)$, and we let $z(r)\defi \xi(t)$. There holds $(1+t)^{d-1}=\left(\frac{2}{R}\right)^{d-1}r^{d-1}$, $\d t=\frac{2}{R}\,\d r$, and $\xi'(t)=\frac{R}{2}z'(r)$. The conclusion then follows easily, since this affine change of variable preserves polynomials.
\end{proof}

We are now ready to prove the main result of this subsection.
Inverse inequalities have been extensively studied in the literature. Seminal works include~\cite[Lem.~2.4]{CaQua:82} (see also~\cite{BeMad:97}) for tensor-product polynomials on parallelotopes, as well as~\cite[Thm.~4.76]{Schwa:98} on triangles/parallelograms. More recently, in a series of works~\cite{CGeHo:14,CDGHo:17,CDGeo:21}, inverse inequalities have been established for essentially arbitrarily-shaped sets, following a composite approach. Here, we adopt a different stategy.
\begin{thm}[Inverse inequality] \label{th:inv}
  Let $p\in\N^*$. There exists $\gamma(\varrho)>0$ such that, for any $z\in\pol^p(X)$,
  \[
  |z|_{1,X}
  \le
  C_{\rm inv}(p,\varrho)\frac{p^2}{h_X}
  \|z\|_{X},
  \]
  where $C_{\rm inv}(p,\varrho) \defi \frac{2d\sqrt{d(d+1)}}{\varrho\,\gamma(\varrho)} C_{\rm MB}(p)$ is $p$-uniformly bounded above and below (it is recalled that the quantity $C_{\rm MB}(p)$ is defined in Corollary~\ref{co:markov}).
\end{thm}
\begin{proof}
  Let $a_0,\dots,a_d$ be $d+1$ points on the hypersphere $S(x_0,\varrho h_X/2)$, forming the vertices of a regular $d$-simplex with isobarycenter $x_0$.
  Define the function $F:B(x_0,h_X)\setminus\cup_{i=0}^d\{a_i\}\to[0,1]$ such that
  \begin{equation*}
    F(x)
    \defi
    \max_{i=0,\dots,d}
    \left|\det\left(\Big(\tfrac{x-a_j}{|x-a_j|}\Big)_{j\neq i}\right)\right|.
  \end{equation*}
  Setting $\hat{a}_i \defi a_i / h_X$ and $\hat{x} \defi x/h_X$, there holds
  \begin{equation*}
    F(x)= \max_{i=0,\dots,d}
    \left|\det\left(\Big(\tfrac{h_X\hat{x}-h_X \hat{a}_j}{|h_X \hat{x}-h_X \hat{a}_j|}\Big)_{j\neq i}\right)\right|
    = \max_{i=0,\dots,d}
    \left|\det\left(\Big(\tfrac{\hat{x}- \hat{a}_j}{|\hat{x}-\hat{a}_j|}\Big)_{j\neq i}\right)\right|.
  \end{equation*}
  Therefore, introducing $\hat{F}:B(x_0,1)\setminus\cup_{i=0}^d\{\hat{a}_i\}\to[0,1]$ such that
  \[\hat{F}(\hat{x})\defi\max_{i=0,\dots,d}\left|\det\left(\Big(\tfrac{\hat{x}- \hat{a}_j}{|\hat{x}-\hat{a}_j|}\Big)_{j\neq i}\right)\right|,\]
  one has $F(x)=\hat{F}(\hat{x})$.
  Now, comparing the maximum with the arithmetic mean, it comes
  \begin{equation*}
    \hat{F}(\hat{x})^2 \ge
    \frac{1}{d+1} \sum_{i=0}^d
    \left|\det\!\left(\Big(\tfrac{\hat{x}-\hat{a}_j}{|\hat{x}-\hat{a}_j|}\Big)_{j\neq i}\right)\right|^2.
  \end{equation*}
  Besides, since $|\hat{x}-\hat{a}_j|\leq|\hat{x}-x_0|+|\hat{a}_j-x_0|\leq 1+\varrho/2$, we infer that
  \begin{equation*}
    \hat{F}(\hat{x})^2 \ge (1 +\varrho/2)^{-2d}\hat{G}(\hat{x}),
  \end{equation*}
  where $\hat{G}:\bar{B(x_0,1)}\to[0,1]$ is defined by
  \begin{equation} \label{eq:Ghat}
    \hat{G}(\hat{x}) \defi \frac{1}{d+1} \sum_{i=0}^d \left|\det\!\left((\hat{x}-\hat{a}_j)_{j\neq i}\right)\right|^2.
  \end{equation}
  Because $a_0,\dots,a_d$ are affinely independent (not co-hyperplanar), $\hat{G}$ is continuous and strictly positive on $\bar{B(x_0, 1)}$. By compactness, $\hat{G}$ attains a strictly positive minimum $m \defi \min_{\bar{B(x_0,1)}}\hat{G}>0$, whose value may only depend on $\varrho$. Setting $\gamma \defi (1 + \varrho/2)^{-d} \sqrt{m} > 0$, we finally infer that
  \begin{equation} \label{eq:inf.F}
    F(x)\ge \gamma \qquad \forall x \in B(x_0, h_X) \setminus\cup_{i=0}^d\{a_i\},
  \end{equation}
  where $\gamma$ solely depends on $\varrho$.
  Now, for each $i\in\{0,\dots,d\}$, define the subset
  \[
  X_i
  \defi
  \left\{
  x\in X\setminus\cup_{j\neq i}\{a_j\} :
  \left|\det\left(\Big(\tfrac{x-a_j}{|x-a_j|}\Big)_{j\neq i} \right)\right|
  \ge \gamma
  \right\}.
  \]
  It is clear that $a_i\in X_i$. Therefore, by~\eqref{eq:inf.F}, and since $X\subset B(x_0,h_X)$, the sets $X_i$ form a covering of $X$.
  
  For $i\in\{0,\dots,d\}$, let $(r_i,\omega_i)$ denote the hyperspherical coordinates system centered at $a_i$. Since $X$ is star-shaped with respect to the ball $B(x_0,\varrho h_X)$, it is star-shaped with respect to every $a_i$, therefore one may describe its boundary $\partial X$ through the radial representations $r_i=R_i(\omega_i)$. Define
  \[
  \til{z}_i(r_i,\omega_i)\defi z(x).
  \]
  There holds
  \[
  \int_{\S^{d-1}}\int_0^{R_i(\omega_i)}
  \bigl|\partial_{r_i} \til{z}_i(r_i,\omega_i)\bigr|^2\, r_i^{d-1}\,\d r_i\,\d s_{\omega_i}   
  =
  \int_X \bigl|\nabla z(x)\cdot \tfrac{x-a_i}{|x-a_i|}\bigr|^2\,\d x.
  \]
  Furthermore, for any fixed $\omega_i\in\S^{d-1}$, since the univariate function $r_i\mapsto \til{z}_i(r_i,\omega_i)=z(r_i\omega_i)$ belongs to $\pol^p\big(\big(0,R_i(\omega_i)\big)\big)$, an application of Corollary~\ref{co:markov} yields
  \[\int_0^{R_i(\omega_i)}
  \bigl|\partial_{r_i} \til{z}_i(r_i,\omega_i)\bigr|^2\, r_i^{d-1}\,\d r_i\leq C_{\rm MB}^2(p)\frac{p^4}{R_i(\omega_i)^2}\int_0^{R_i(\omega_i)}\til{z}_i(r_i,\omega_i)^2\,r_i^{d-1}\,\d r_i.\]
  Integrating the latter inequality over all $\omega_i\in\S^{d-1}$, and using that $R_i(\omega_i)\geq\varrho h_X/2$, we infer that
  \begin{equation} \label{eq:inv.inter}
    \int_X\bigl|\nabla z(x)\cdot \tfrac{x-a_i}{|x-a_i|}\bigr|^2\,\d x\leq C_{\rm MB}^2(p)\frac{4}{\varrho^2}\frac{p^4}{h_X^2}\int_X z(x)^2\,\d x.
  \end{equation}
  We are left with relating the left-hand side of~\eqref{eq:inv.inter} with $|z|_{1,X}^2$.

  Let $(e_1,\dots,e_d)$ denote the canonical basis of $\R^d$ and, for $j=1,\dots,d$, let $\pi_j$ be the orthogonal projection onto the direction $e_j$.
  Fix $i\in\{0,\dots,d\}$, and set $(b_1,\dots,b_d)\defi (a_j)_{j\neq i}$.
  For $x\in X_i$, define the matrix
  \[
  M_x
  \defi
  \begin{pmatrix}
    \frac{\pi_1(x-b_1)}{|x-b_1|} & \cdots & \frac{\pi_1(x-b_d)}{|x-b_d|} \\
    \vdots & & \vdots \\
    \frac{\pi_d(x-b_1)}{|x-b_1|} & \cdots & \frac{\pi_d(x-b_d)}{|x-b_d|}
  \end{pmatrix}.
  \]
  By construction, the matrix $M_x$ is invertible on $X_i$, and
  \[M_x^{-1} = (\det M_x)^{-1}(\mathrm{Com}\,M_x)^\top.\]
  Each entry of the cofactor matrix $\mathrm{Com}\,M_x$ is (modulo the sign) the determinant of a $(d-1)\times(d-1)$ submatrix of $M_x$.
  Furthermore, since each column of $M_x$ has Euclidean norm one, Hadamard’s inequality yields $\bigl|(\mathrm{Com}\,M_x)_{pq}\bigr| \le 1$.
  Consequently,
  \[
  \|\mathrm{Com}\,M_x\|_{l^1} \le d,
  \qquad
  \|\mathrm{Com}\,M_x\|_{l^\infty} \le d.
  \]
  Using the standard matrix inequality
  $\|M\| \le \sqrt{\|M\|_{l^1}\|M\|_{l^\infty}}$, we infer $\|\mathrm{Com}\,M_x\| \le d$.
  Since $|\det M_x|\ge\gamma$ on $X_i$, it follows that
  \[
  \|M_x^{-\top}\|^2 \le \left(\frac{d}{\gamma}\right)^2.
  \]
  Therefore, for any $x\in X_i$,
  \begin{align*}
    |\nabla z(x)|^2
    &= |M_x^{-\top}M_x^\top\nabla z(x)|^2 \le \|M_x^{-\top}\|^2\,|M_x^\top\nabla z(x)|^2 \\
    &\le \left(\frac{d}{\gamma}\right)^2
    \sum_{j=1}^d\;
    \bigl|\nabla z(x)\cdot\tfrac{x-b_j}{|x-b_j|}\bigr|^2.
  \end{align*}
  Integrating over $X_i$, using that $X_i\subset X$, and invoking~\eqref{eq:inv.inter}, we obtain
  \begin{equation*}
    \int_{X_i} |\nabla z(x)|^2\,\d x
    \le
    \left(\frac{d}{\gamma}\right)^2
    \sum_{j=1}^d
    \int_{X}
    \bigl|\nabla z(x)\cdot\tfrac{x-b_j}{|x-b_j|}\bigr|^2\,\d x
    \le
    \frac{d^3}{\gamma^2}
    C_{\rm MB}^2(p)\frac{4}{\varrho^2}\frac{p^4}{h_X^2}\|z\|_X^2.
  \end{equation*}
  Hence, since the $X_i$'s form a covering of $X$, there holds
  \[
  \int_X |\nabla z(x)|^2\,\d x
  \le
  \sum_{i=0}^d \int_{X_i} |\nabla z(x)|^2\,\d x
  \le
  \frac{d^3(d+1)}{\gamma^2}
  C_{\rm MB}^2(p)\frac{4}{\varrho^2}\frac{p^4}{h_X^2}\|z\|_X^2.
  \]
  This concludes the proof.
\end{proof}

\begin{rmk}[Dependency with respect to $\varrho$] \label{re:gamma}
  The multiplicative constant in the inverse inequality of Theorem~\ref{th:inv} behaves like $(\varrho\gamma(\varrho))^{-1}$. In dimensions $2$ and $3$, one can prove that $\gamma(\varrho)\geq C_d\varrho^d$, yielding a dependency of the resulting multiplicative constant in $\varrho^{-(d+1)}$. We conjecture that this behavior remains valid for any dimension, but we have only been able to prove it for $d\in\{2,3\}$. We point the reader to Appendix~\ref{ap:gamma}. For those dimensions (and up to $d=5$ if our conjecture is true), our result improves on~\cite[Cor.~4.24]{CDGeo:21}, where the multiplicative constant in the inverse inequality behaves like $\varrho^{-\frac{d+7}{2}}$.
\end{rmk}

Combining the inverse inequality of Theorem~\ref{th:inv} with the multiplicative trace inequality of Lemma~\ref{le:tr-stand}, one can infer a discrete trace inequality, which generalizes to star-shaped elements the results of~\cite[Thm.~5]{WarHe:03} valid on simplices, and of~\cite[Lem.~3.1]{BuErn:07} valid on parallelotopes for tensor-product polynomials (cf.~also~\cite[Thm.~4.76]{Schwa:98} on triangles/parallelograms).
Similar (in spirit) results have been derived in~\cite{CGeHo:14,CDGHo:17,CDGeo:21} following a composite approach, for sets of even more general shapes.
\begin{thm}[Discrete trace inequality] \label{th:inv.tr}
  Let $p\in\N^*$. For any $z\in\pol^p(X)$, there holds
  \[
  \|z\|_{\partial X}
  \le
  C_{\rm inv}^\partial(p,\varrho)\frac{p}{h_X^{\nicefrac12}}
  \|z\|_{X},
  \]
  where $C_{\rm inv}^\partial(p,\varrho) \defi \sqrt{\frac{d}{\varrho p^2}+2\frac{C_{\rm inv}(p,\varrho)}{\varrho}}$ is $p$-uniformly bounded above and below (it is recalled that the quantity $C_{\rm inv}(p,\varrho)$ is defined in Theorem~\ref{th:inv}).
\end{thm}

\begin{rmk}[Case $p=0$] \label{re:pz.dis.tra}
  Reasoning as in Remark~\ref{re:pz.bnd.sta}, one can easily show that, for any $z\in\pol^0(X)$,
  \[\|z\|_{\partial X}\leq\sqrt{\frac{d}{\varrho}}\frac{1}{h_X^{\nicefrac12}}\|z\|_X.\]
\end{rmk}

\section{A posteriori error analysis} \label{se:apost}

We aim to provide, in this section, an application of the discrete functional analysis tools developed in Section~\ref{se:main}. Adopting the Poisson problem as a toy model, we perform the $hp$-a posteriori error analysis of a large class of HHO methods (covering different choices of bulk polynomial degree and/or stabilization) over star-shaped polytopal meshes. We derive, in particular, a fully computable (as soon as one is able to estimate the local chunkiness parameters), guaranteed upper bound, together with a $p$-explicit (local) lower bound on the discretization error.

In what follows, $\Omega$ denotes a polytopal domain of $\R^d$, that is, an open, bounded, connected, Lipschitz polytopal set in $\R^d$, $d\in\{2,3\}$. Given $f\in L^2(\Omega)$, we seek $u\in H^1_0(\Omega)$ such that
\begin{equation} \label{eq:poisson}
  \mathrm{b}(u,v)\defi\int_{\Omega}\nabla u\cdot\nabla v=\int_{\Omega}fv\ifed\mathrm{\ell}(v)\qquad\forall v\in H^1_0(\Omega).
\end{equation}

\subsection{Discrete framework} \label{sse:dis.fra}

We consider polytopal meshes $\M_h\defi(\T_h,\F_h)$ of the domain $\Omega$ in the sense of~\cite[Def.~1.4]{DPDro:20}. The set $\T_h$ collects the (polytopal) mesh elements, generically denoted by $T$ and of diameter $h_T$, whereas the set $\F_h$ collects the (hyperplanar) mesh faces, generically denoted by $F$ and of diameter $h_F$. The set $\F_h$ is partitioned into interior $\F_h^{\rm i}$ and boundary $\F_h^{\rm b}$ faces. It is further assumed that, for all $T\in\T_h$, the polytopal set $T$ is star-shaped with respect to a ball $B(x_T,\varrho_Th_T)$ centered at $x_T\in\mathring{T}$ and of radius $\varrho_Th_T$, for some $\varrho_T\in(0,\frac12)$. For any $T\in\T_h$, we denote by $\F_T$ the subset of $\F_h$ collecting the mesh faces pertaining to $\partial T$, and by $\mathrm{n}_{\partial T}$ the almost everywhere defined outward unit normal vector to $\partial T$ (consistently with our notation so far).
For any $F\in\F_h$, we also introduce the set $\T_F\defi\{T\in\T_h\mid F\in\F_T\}$, which consists of either one (if $F\in\F_h^{\rm b}$) or two (if $F\in\F_h^{\rm i}$) mesh elements.
The size of the mesh $\M_h$ is finally defined by $h\defi\max_{T\in\T_h}h_T$.
For further use, we also introduce, for any given $T\in\T_h$, the following sets of mesh elements and faces sharing at least one vertex with $T$:
\begin{equation} \label{eq:TVT.FVT}
  \T_{\mathcal{V},T}\defi\big\{T'\in\T_h\mid\bar{T'}\cap\bar{T}\neq\emptyset\big\},\qquad\F_{\mathcal{V},T}\defi\big\{F\in\F_h\mid\bar{F}\cap\partial T\neq\emptyset\big\}.
\end{equation}

Since our construction hinges on an Oswald-type interpolator (cf.~Section~\ref{sse:effic}), we shall further assume that, for any polytopal mesh $\M_h$, there exists a matching simplicial submesh $\mathfrak{M}_h\defi(\mathfrak{T}_h,\mathfrak{F}_h)$ in the sense of~\cite[Def.~1.7]{DPDro:20}, that is (i) shape-regular in the sense of Ciarlet, and (ii) such that each subsimplex included in a polytopal element $T\in\T_h$ has diameter comparable to that of the element $T$. Locally to any $T\in\T_h$, regularity is measured through a parameter $\upsilon_T\in(0,1)$ so that, for all $\tau\in\mathfrak{T}_T\defi\{\tau\in\mathfrak{T}_h\mid\tau\subset T\}$ with diameter $h_\tau$ and inradius $r_\tau$, there holds (i) $2r_\tau\geq\upsilon_T h_\tau$, and (ii) $h_\tau\geq\upsilon_T h_T$. Direct calculations (cf.~\cite[Lem.~1.12]{DPDro:20}) then show that
\begin{equation} \label{eq:geo.bnd}
  \car(\F_T)\leq (d+1)\lfloor\upsilon_T^{-2d}\rfloor,\qquad\qquad \upsilon_T^2h_T\leq h_F\leq h_T\quad\forall F\in\F_T.
\end{equation}
Note that the local regularity parameter $\upsilon_T$ is not directly correlated to the chunkiness parameter $\varrho_T$ of the element $T\in\T_h$. For instance, in the case of a roundish polytopal element converging to a ball, whereas the chunkiness parameter will tend to a half, the local regularity parameter will instead tend to zero. This is due to the fact that the boundary of the element will be made up of more and more tiny faces.

We adopt the following measure of regularity for refined mesh sequences. Following~\cite[Def.~1.9]{DPDro:20}, we shall assume that there is $\upsilon\in(0,1)$ such that, for all members $\M_h=(\T_h,\F_h)$ of the refined mesh sequence, and for all elements $T\in\T_h$, there holds $\upsilon_T\geq\upsilon$. The parameter $\upsilon$ is then referred to as the (global) mesh regularity parameter. We also assume that there is $\varrho\in(0,\frac12)$ such that, for all $\M_h$ in the refined mesh sequence, and for all $T\in\T_h$, there holds $\varrho_T\geq\varrho$.
In the sequel, we employ the symbol $\lesssim$ to hide multiplicative constants only (possibly) depending on $\upsilon$, $\varrho$, and $d$.

\subsection{HHO discretization} \label{sse:hho}

Consistently with our notation so far, for $n\in\N$, and for any $T\in\T_h$ and $F\in\F_h$, the spaces $\pol^n(T)$ and $\pol^n(F)$ are spanned by the restrictions to $T$ and $F$ of the polynomials in $\pol^n_d$. By~\cite[Prop.~1.23]{DPDro:20}, $\pol^n(F)$ is isomorphic to $\pol^n_{d-1}$. For any $T\in\T_h$, we introduce the broken polynomial space $\pol^n(\F_T)\defi\{\phi\in L^2(\partial T)\mid \phi_{\mid F}\in\pol^n(F)\,\forall F\in\F_T\}$. Similarly, we set $\pol^n(\T_h)\defi\{v\in L^2(\Omega)\mid v_{\mid T}\in\pol^n(T)\,\forall T\in\T_h\}$ and $\pol^n(\F_h)\defi\{\phi\in L^2(\partial\T_h)\mid\phi_{\mid F}\in\pol^n(F)\,\forall F\in\F_h\}$, where $\partial\T_h$ denotes the mesh skeleton.

Let $p,q\in\N$ with $q\in\{p-1,p,p+1\}$ be two given integers. Locally to any $T\in\T_h$, we consider the following HHO space of unknowns:
\begin{equation*}
  \und{U}^{q,p}_T\defi\pol^q(T)\times\pol^p(\F_T).
\end{equation*}
A generic element $\und{v}_T\in\und{U}^{q,p}_T$ is decomposed as $\und{v}_T=(v_T,v_{\F_T})\in\pol^q(T)\times\pol^p(\F_T)$. For any function $v\in H^1(T)$, $\und{I}^{q,p}_Tv\in\und{U}^{q,p}_T$ denotes the local interpolate of $v$ given by
\begin{equation} \label{eq:IT}
  \und{I}^{q,p}_Tv\defi\big(\pi^q_Tv,\pi^p_{\F_T}v\big).
\end{equation}
The notation $\pi^p_{\F_T}v$ is a shorthand for $\pi^p_{\F_T}(v_{\mid\partial T})$ where, for any $\phi\in L^2(\partial T)$, $\pi^p_{\F_T}\phi\in\pol^p(\F_T)$ is defined by $\big(\pi^p_{\F_T}\phi\big)_{\mid F}\defi\pi^p_F(\phi_{\mid F})$ for all $F\in\F_T$.
At the global level, the HHO space of unknowns is given by
\begin{equation*}
  \und{U}^{q,p}_h\defi\pol^q(\T_h)\times\pol^p(\F_h).
\end{equation*}
A generic element $\und{v}_h\in\und{U}^{q,p}_h$ is decomposed as $\und{v}_h=(v_{\T_h},v_{\F_h})\in\pol^q(\T_h)\times\pol^p(\F_h)$, and its restriction to any given $T\in\T_h$ is, consistently, denoted by $\und{v}_T=(v_T,v_{\F_T})\in\und{U}^{q,p}_T$.
For any function $v\in H^1(\Omega)$, $\und{I}^{q,p}_hv\in\und{U}_h^{q,p}$ denotes the global interpolate of $v$ given by
\begin{equation} \label{eq:Ih}
  \und{I}^{q,p}_hv\defi\big(\pi^q_{\T_h}v,\pi^p_{\F_h}v\big),
\end{equation}
where $\pi^q_{\T_h}v\in\pol^q(\T_h)$ is defined by $\big(\pi^q_{\T_h}v\big)_{\mid T}\defi\pi^q_T(v_{\mid T})$ for all $T\in\T_h$. The notation $\pi^p_{\F_h}v$ is a shorthand for $\pi^p_{\F_h}(v_{\mid\partial\T_h})$ where, for any $\phi\in L^2(\partial\T_h)$, $\pi^p_{\F_h}\phi\in\pol^p(\F_h)$ is defined by $\big(\pi^p_{\F_h}\phi\big)_{\mid F}\defi\pi^p_F(\phi_{\mid F})$ for all $F\in\F_h$. It can be readily verified that $\und{I}^{q,p}_T(v_{\mid T})$, as defined by~\eqref{eq:IT}, is indeed the restriction to the element $T\in\T_h$ of $\und{I}^{q,p}_hv$, as defined by~\eqref{eq:Ih}.
For further use, we also set $\und{U}^{q,p}_{h,0}\defi\pol^q(\T_h)\times\pol^p_0(\F_h)$, where $\pol^p_0(\F_h)\defi\{\phi\in\pol^p(\F_h)\mid\phi_{\mid\partial\Omega}\equiv 0\}$. 

We introduce the local potential reconstruction operator $\mathfrak{p}^{p+1}_T:\und{U}^{q,p}_T\to\pol^{p+1}(T)$ defined as follows: for any $\und{v}_T\in\und{U}^{q,p}_T$, $\mathfrak{p}^{p+1}_T\und{v}_T\in\pol^{p+1}(T)$ solves
\begin{equation} \label{eq:pT}
  \left\{
  \begin{split}
    \int_T\nabla\mathfrak{p}^{p+1}_T\und{v}_T\cdot\nabla z&=-\int_Tv_T\laplace z+\int_{\partial T}v_{\F_T}\nabla z_{\mid\partial T}\cdot\mathrm{n}_{\partial T}\qquad\forall z\in\pol^{p+1}(T),\\
    \int_T\mathfrak{p}^{p+1}_T\und{v}_T&=\int_Tv_T.
  \end{split}
  \right.
\end{equation}
The potential reconstruction is polynomially consistent in the sense that, for any $v\in\pol^{p+1}(T)$, there holds $\mathfrak{p}^{p+1}_T\und{I}^{q,p}_Tv=v$.
Furthermore, leveraging the discrete trace inequality of Theorem~\ref{th:inv.tr} (or Remark~\ref{re:pz.dis.tra} when $q=1$ or $p=0$), and recalling that $q-1\leq p\leq p+1$, it comes
\begin{equation} \label{eq:bnd.grad.vT}
  \|\nabla v_T\|_T\lesssim\|\nabla\mathfrak{p}_T^{p+1}\und{v}_T\|_T+(p+1)h_T^{-\nicefrac12}\|v_{\F_T}-\pi^p_{\F_T}v_T\|_{\partial T},
\end{equation}
and
\begin{equation} \label{eq:bnd.grad.pT}
  \|\nabla\mathfrak{p}^{p+1}_T\und{v}_T\|_T\lesssim\|\nabla v_T\|_T+(p+1)h_T^{-\nicefrac12}\|v_{\F_T}-\pi^p_{\F_T}v_T\|_{\partial T}.
\end{equation}
\begin{lem}[Two useful properties]
  For all $\und{v}_T\in\und{U}^{q,p}_T$, the following holds true:
  \begin{equation} \label{eq:I-PI.vT.bnd}
    \|v_T-\pi^p_{\F_T}v_T\|_{\partial T}\lesssim\left(\frac{h_T}{p+1}\right)^{\nicefrac12}\left(\|\nabla\mathfrak{p}_T^{p+1}\und{v}_T\|_T+(p+1)h_T^{-\nicefrac12}\|v_{\F_T}-\pi^p_{\F_T}v_T\|_{\partial T}\right),
  \end{equation}
  \begin{equation} \label{eq:grad.pT-vT}
    \|\nabla(\mathfrak{p}_T^{p+1}\und{v}_T-v_T)\|_T\lesssim (p+1)h_T^{-\nicefrac12}\|v_{\F_T}-\pi^p_{\F_T}v_T\|_{\partial T}.
  \end{equation}
\end{lem}
\begin{proof}
  The first result is non-trivial only in the case $q=p+1$. To prove it, we remark that
  \[\|v_T-\pi^p_{\F_T}v_T\|_{\partial T}=\min_{z\in\pol^p(\F_T)}\|v_T-z\|_{\partial T}\leq\|v_T-[\pi^p_Tv_T]_{\mid\partial T}\|_{\partial T},\]
  and we invoke the boundary $hp$-approximation result~\eqref{eq:pf-trace} to infer that
  \[\|v_T-\pi^p_{\F_T}v_T\|_{\partial T}\lesssim\left(\frac{h_T}{p+1}\right)^{\nicefrac12}\|\nabla v_T\|_T.\]
  The conclusion readily follows from~\eqref{eq:bnd.grad.vT}.
  The proof of the second result closely follows that of~\cite[Lem.~3.1]{DoErn:26} and is skipped for brevity.
\end{proof}

At the local level, we are going to discretize the bilinear form $\mathrm{b}$ from Problem~\eqref{eq:poisson} as
\begin{equation} \label{eq:bT}
  \mathrm{b}_T(\und{w}_T,\und{v}_T)\defi\int_T\nabla\mathfrak{p}^{p+1}_T\und{w}_T\cdot\nabla\mathfrak{p}^{p+1}_T\und{v}_T+\mathrm{s}_T(\und{w}_T,\und{v}_T),
\end{equation}
where the symmetric positive semi-definite bilinear form $\mathrm{s}_T:\und{U}^{q,p}_T\times\und{U}^{q,p}_T\to\R$ is a stabilization chosen so as to satisfy the two following requirements, where, for convenience, we have introduced the notation $|{\cdot}|_{\mathrm{s},T}\defi\mathrm{s}_T({\cdot},{\cdot})^{\nicefrac12}$ for the corresponding seminorm.
\begin{enumerate}[label=\upshape(R\arabic*),ref=(R\arabic*)]
  \item\label{it:r1} $[$Stability and boundedness$]$ For all $\und{v}_T\in\und{U}^{q,p}_T$, there holds
    \begin{equation} \label{eq:r1.stab}
      (p+1)^2h_T^{-1}\|v_{\F_T}-\pi^p_{\F_T}v_T\|_{\partial T}^2\lesssim\alpha_\circ\|\nabla\mathfrak{p}_T^{p+1}\und{v}_T\|_T^2+\alpha_\partial\,|\und{v}_T|_{\mathrm{s},T}^2,
    \end{equation}
    \begin{equation} \label{eq:r1.bnd}
      |\und{v}_T|_{\mathrm{s},T}^2\lesssim\beta_\circ\|\nabla v_T\|_T^2+\beta_\partial (p+1)^2h_T^{-1}\|v_{\F_T}-\pi^p_{\F_T}v_T\|_{\partial T}^2.
    \end{equation}
  \item\label{it:r2} $[$Polynomial consistency$]$ For any $w\in\pol^{p+1}(T)$, $\mathrm{s}_T(\und{I}^{q,p}_Tw,\und{v}_T)=0$ for all $\und{v}_T\in\und{U}^{q,p}_T$.
\end{enumerate}
In~\ref{it:r1}, the non-negative multiplicative constants $\alpha_\circ,\alpha_\partial$ and $\beta_\circ,\beta_\partial$ appearing in~\eqref{eq:r1.stab} and~\eqref{eq:r1.bnd} may only depend on $p$.
Combining~\eqref{eq:bnd.grad.vT} and~\eqref{eq:r1.stab}, we infer the local stability bound
\begin{equation*} 
  \alpha\big(\|\nabla v_T\|_T^2+(p+1)^2h_T^{-1}\|v_{\F_T}-\pi^p_{\F_T}v_T\|_{\partial T}^2\big)\lesssim\mathrm{b}_T(\und{v}_T,\und{v}_T)\qquad\forall\und{v}_T\in\und{U}^{q,p}_T,
\end{equation*}
with $\alpha\defi\big[\max\big(1+\alpha_\circ,\alpha_\partial\big)\big]^{-1}$. From~\eqref{eq:bnd.grad.pT} and~\eqref{eq:r1.bnd}, we also infer local boundedness under the form
\begin{equation*} 
  \mathrm{b}_T(\und{v}_T,\und{v}_T)\lesssim\beta\big(\|\nabla v_T\|_T^2+(p+1)^2h_T^{-1}\|v_{\F_T}-\pi^p_{\F_T}v_T\|_{\partial T}^2\big)\qquad\forall\und{v}_T\in\und{U}^{q,p}_T,
\end{equation*}
with $\beta\defi\max\big(1+\beta_\circ,1+\beta_\partial\big)$.
Turning now to the polynomial consistency requirement~\ref{it:r2}, following~\cite[Lem.~2.11]{DPDro:20}, it can be translated into a structural design principle for $\mathrm{s}_T$. 
A stabilization bilinear form $\mathrm{s}_T$ is polynomially consistent if and only if it writes, for any $\und{w}_T,\und{v}_T\in\und{U}^{q,p}_T$,
\[\mathrm{s}_T(\und{w}_T,\und{v}_T)=\hat{\mathrm{s}}_T(\und{w}_T-\und{I}^{q,p}_T\mathfrak{p}^{p+1}_T\und{w}_T,\und{v}_T-\und{I}^{q,p}_T\mathfrak{p}^{p+1}_T\und{v}_T),\]
where $\hat{\mathrm{s}}_T:\und{U}^{q,p}_T\times\und{U}^{q,p}_T\to\R$ is some symmetric positive semi-definite bilinear form.
\begin{rmk}[Classical HHO stabilizations]
  Standard HHO stabilizations include
  \begin{equation} \label{eq:original}
    \hat{\mathrm{s}}_T(\und{z}_T,\und{y}_T)\defi \gamma_\partial h_T^{-1}\int_{\partial T}\pi^p_{\F_T}(z_{\F_T}-z_T)\pi^p_{\F_T}(y_{\F_T}-y_T),
  \end{equation}
  which is the original one, and
  \begin{equation} \label{eq:vem}
    \hat{\mathrm{s}}_T(\und{z}_T,\und{y}_T)\defi \gamma_\circ h_T^{-2}\int_Tz_Ty_T+\gamma_\partial h_T^{-1}\int_{\partial T}z_{\F_T}y_{\F_T},
  \end{equation}
  which is a VEM-inspired variant, where the multiplicative constants $\gamma_\circ,\gamma_\partial$ may only depend on $p$.
\end{rmk}
\noindent
Let us now define the local difference operator $\und{\delta}_T^{q,p}:\pol^p(\F_T)\to\und{U}^{q,p}_T$ as follows: for any $\phi\in\pol^p(\F_T)$, $\und{\delta}_T^{q,p}\phi\defi(0,\phi)-\und{I}^{q,p}_T\mathfrak{p}^{p+1}_T(0,\phi)$. It can be readily verified that, for any $\und{v}_T\in\und{U}^{q,p}_T$, $\und{v}_T-\und{I}^{q,p}_T\mathfrak{p}^{p+1}_T\und{v}_T=\und{\delta}^{q,p}_T\big(v_{\F_T}-\pi^p_{\F_T}v_T\big)$. Therefore, a stabilization bilinear form $\mathrm{s}_T$ is polynomially consistent if and only if it writes, for any $\und{w}_T,\und{v}_T\in\und{U}^{q,p}_T$,
\[\mathrm{s}_T(\und{w}_T,\und{v}_T)=\mathrm{s}_{\partial T}(w_{\F_T}-\pi^p_{\F_T}w_T,v_{\F_T}-\pi^p_{\F_T}v_T),\]
where the symmetric positive semi-definite bilinear form $\mathrm{s}_{\partial T}:\pol^p(\F_T)\times\pol^p(\F_T)\to\R$ is given by $\mathrm{s}_{\partial T}\defi\hat{\mathrm{s}}_T(\und{\delta}_T^{q,p}\cdot,\und{\delta}^{q,p}_T\cdot)$.
An important consequence of this additional structural property of the stabilization is the following. Let $R_{\F_T}^p:\und{U}^{q,p}_T\to\pol^p(\F_T)$ be such that, for any $\und{w}_T\in\und{U}^{q,p}_T$,
\begin{equation} \label{eq:RFT.def}
  \int_{\partial T}R_{\F_T}^p\und{w}_T\phi=\mathrm{s}_{\partial T}(w_{\F_T}-\pi^p_{\F_T}w_T,\phi)\qquad\forall\phi\in\pol^p(\F_T).
\end{equation}
The element $R_{\F_T}^p\und{w}_T\in\pol^p(\F_T)$ is uniquely defined as the Riesz representative of the (bounded) linear form $\phi\mapsto\mathrm{s}_{\partial T}(w_{\F_T}-\pi^p_{\F_T}w_T,\phi)$ in the Hilbert space $(\pol^p(\F_T),\|{\cdot}\|_{\partial T})$. It then follows, by definition of $R_{\F_T}^p$, that
\begin{equation} \label{eq:sT.RFT}
  \mathrm{s}_T(\und{w}_T,\und{v}_T)=\int_{\partial T}R_{\F_T}^p\und{w}_T\big(v_{\F_T}-\pi^p_{\F_T}v_T\big).
\end{equation}
\begin{rmk}[Stabilization~\eqref{eq:original} with $q=p+1$] \label{re:leh.sch}
  For a choice~\eqref{eq:original} of stabilization with $q=p+1$, one recovers a Lehrenfeld--Sch\"oberl-type stabilization, which writes
  \[\mathrm{s}_T(\und{w}_T,\und{v}_T)=\gamma_\partial h_T^{-1}\int_T(w_{\F_T}-\pi^p_{\F_T}w_T)(v_{\F_T}-\pi^p_{\F_T}v_T).\]
  In that case, there holds $R^p_{\F_T}\und{w}_T=\gamma_\partial h_T^{-1}(w_{\F_T}-\pi^p_{\F_T}w_T)$ and $\|R^p_{\F_T}\und{w}_T\|_{\partial T}=(\gamma_\partial/h_T)^{\nicefrac12}|\und{w}_T|_{\mathrm{s},T}$.
  Moreover, local stability and boundedness hold true with multiplicative constants $\alpha_\circ=\beta_\circ=0$ and $\alpha_\partial=(p+1)^2/\gamma_\partial$, $\beta_\partial=\gamma_\partial/(p+1)^2$.
\end{rmk}
\begin{rmk}[Scalings in $p$] \label{re:scaling}
  In~\cite{DoErn:26} (restricted to simplices), the Lehrenfeld--Sch\"oberl case of Remark~\ref{re:leh.sch} is studied. Therein, the scaling $\gamma_\partial=(p+1)^2$ is advocated, which yields local stability and boundedness with multiplicative constants $\alpha_\circ=\beta_\circ=0$ and $\alpha_\partial=\beta_\partial=1$. This choice results in an energy-norm $hp$-a priori error estimate which is $p$-suboptimal of a factor $1/2$. This $p$-suboptimality is a direct by-product of the stabilization's scaling (cf.~Lem.~4.1 therein). Other scalings can be employed. For instance, in~\cite{DPHos:26}, still for the stabilization~\eqref{eq:original} but for $q=p$, the scaling $\gamma_\partial=p+1$ is proposed. It yields local stability and boundedness with constants $\alpha_\circ=\alpha_\partial=p+1$ and $\beta_\circ=\beta_\partial=1$. This choice results in a $p$-optimal energy-norm $hp$-a priori error estimate. In~\cite{DPHos:26}, two sufficient properties are identified so as to guarantee $p$-optimality of $hp$-a priori error estimates. Whereas the second property is a quantitative rewriting of~\ref{it:r2}, the first property writes
  \[\|v_{\F_T}-v_T\|_{\partial T}^2\lesssim\frac{h_T}{p+1}\mathrm{b}_T(\und{v}_T,\und{v}_T).\]
  For $q\in\{p-1,p\}$, we see from~\eqref{eq:r1.stab} that such a property is satisfied when $\alpha_\circ=\alpha_\partial=p+1$. These values of $\alpha_\circ,\alpha_\partial$ are precisely the ones resulting from the choice~\eqref{eq:original} of stabilization with scaling $\gamma_\partial=p+1$, and this independently of the value of $q$. Therefore, the analysis of~\cite{DPHos:26} for $q=p$ also extends to $q=p-1$.
  As opposed, in the case $q=p+1$, one can see from a simple triangle inequality that controlling $\|v_{\F_T}-v_T\|_{\partial T}$ also requires to control $\|v_T-\pi^p_{\F_T}v_T\|_{\partial T}$. Combining~\eqref{eq:I-PI.vT.bnd} and~\eqref{eq:r1.stab}, this last addend satisfies
  \[\|v_T-\pi^p_{\F_T}v_T\|_{\partial T}^2\lesssim\frac{h_T}{p+1}\left((1+\alpha_\circ)\|\nabla\mathfrak{p}_T^{p+1}\und{v}_T\|_T^2+\alpha_\partial|\und{v}_T|_{\mathrm{s},T}^2\right),\]
  which exhibits, for a scaling $\gamma_\partial=p+1$ in~\eqref{eq:original}, the same $1/2$-order $p$-suboptimality that was already conceded in~\cite{DoErn:26} (therein for a scaling $\gamma_\partial=(p+1)^2$).
\end{rmk}

Last, at the local level, we discretize the linear form $\mathrm{\ell}$ from Problem~\eqref{eq:poisson} as
\begin{equation} \label{eq:lT}
  \mathrm{\ell}_T(\und{v}_T)\defi\int_Tf v_T.
\end{equation}
We are now in position to write down the discrete HHO problem. It consists in seeking $\und{u}_h\in\und{U}_{h,0}^{q,p}$ s.t.
\begin{equation} \label{eq:poisson.d}
  \mathrm{b}_h(\und{u}_h,\und{v}_h)\defi\sum_{T\in\T_h}\mathrm{b}_T(\und{u}_T,\und{v}_T)=\sum_{T\in\T_h}\mathrm{\ell}_T(\und{v}_T)\ifed\mathrm{\ell}_h(\und{v}_h)\qquad\forall\und{v}_h\in\und{U}^{q,p}_{h,0},
\end{equation}
where the local discrete bilinear $\mathrm{b}_T$ and linear $\mathrm{\ell}_T$ forms are respectively defined in~\eqref{eq:bT} and~\eqref{eq:lT}.
Classically, the stability requirement~\ref{it:r1} on the (local) stabilization ensures that the discrete problem~\eqref{eq:poisson.d} admits a unique solution.

\subsection{Reliability bound}

Let $\mathfrak{p}^{p+1}_h:\und{U}^{q,p}_h\to\pol^{p+1}(\T_h)$ denote the global potential reconstruction operator: for any $\und{v}_h\in\und{U}^{q,p}_h$,
\[\big(\mathfrak{p}^{p+1}_h\und{v}_h\big)_{\mid T}\defi\mathfrak{p}^{p+1}_T\und{v}_T\qquad\forall T\in\T_h.\]
Letting $\nabla_h$ denote the broken gradient operator over the broken $H^1$ space $H^1(\T_h)$, we aim to show here an upper bound on the discretization error of the form
\begin{equation*} 
  \|\nabla_h (u-\mathfrak{p}_h^{p+1} \underline{u}_h)\|_{\Omega} \leq \eta,
\end{equation*}
where the estimator $\eta$ is fully computable as soon as the local chunkiness parameters can be estimated.

Let us first extend the continuous bilinear form $\mathrm{b}$ to $H^1(\T_h) \times H^1(\T_h)$ by replacing $\nabla$ with its broken analogue $\nabla_h$. Let an integer $n \geq 1$ be given. For any $z_h \in \pol^n(\T_h)$, we define the residual $\mathcal{R}(z_h) \in H^{-1}(\Omega)$ such that, for any $\varphi \in H_0^1(\Omega)$, 
\begin{equation} \label{eq:res.def}
  \langle \mathcal{R}(z_h), \varphi \rangle_{H^{-1}, H_0^1} \defi \mathrm{b}(u-z_h, \varphi) = \mathrm{\ell}(\varphi) - \mathrm{b}(z_h, \varphi).
\end{equation}
The following result is classical, yet we remind the reader its proof for completeness.
\begin{lem}[Abstract estimate] \label{le:abs-est}
  For any $z_h \in \pol^n(\T_h)$, the following identity holds true:
  \begin{equation} \label{eq:abs-est}
    \|\nabla_h(u - z_h)\|_\Omega^2
    =
    \min_{\varphi \in H_0^1(\Omega)}
    \|\nabla_h(\varphi - z_h)\|_\Omega^2
    +
    \left(
    \max_{\substack{\varphi \in H_0^1(\Omega)\\
        |\varphi|_{1,\Omega}=1}}
    \langle \mathcal{R}(z_h), \varphi \rangle_{H^{-1},H_0^1}
    \right)^2.
  \end{equation}
\end{lem}
\begin{proof}
  On the one hand, let $\psi \in H_0^1(\Omega)$ satisfy
  \begin{equation} \label{eq:psi-def}
    \mathrm{b}(\psi,\varphi) = \mathrm{b}(z_h,\varphi)\qquad \forall \varphi \in H_0^1(\Omega).
  \end{equation}
  The function $\psi$ is uniquely defined as the Riesz representative of the bounded linear form $\varphi \mapsto \mathrm{b}(z_h,\varphi)$ in the Hilbert space $(H^1_0(\Omega),|{\cdot}|_{1,\Omega})$.
  Moreover, $\psi$ satisfies the characterization
  \begin{equation*}
    \|\nabla_h(\psi-z_h)\|_\Omega^2
    =
    \min_{\varphi \in H_0^1(\Omega)}
    \|\nabla_h(\varphi-z_h)\|_\Omega^2.
  \end{equation*}
  On the other hand, there holds
  \begin{equation*}
    \|\nabla(u-\psi)\|_\Omega
    =
    \max_{\substack{\varphi \in H_0^1(\Omega)\\
        |\varphi|_{1,\Omega} = 1}}
    \mathrm{b}(u-\psi,\varphi)
    =
    \max_{\substack{\varphi \in H_0^1(\Omega)\\
        |\varphi|_{1,\Omega} = 1}}
    \langle \mathcal{R}(z_h), \varphi \rangle_{H^{-1},H_0^1},
  \end{equation*}
  where we have used, in the last step, the linearity of $\mathrm{b}$ in its first argument, followed by the definition~\eqref{eq:res.def} of the residual together with~\eqref{eq:psi-def}.
  Finally, since $(\psi-z_h)$ is, by construction, $\mathrm{b}$-orthogonal to $H_0^1(\Omega)$, Pythagoras’s theorem yields
  \begin{equation*}
    \|\nabla_h(u - z_h)\|_\Omega^2
    =
    \|\nabla(u - \psi)\|_\Omega^2
    +
    \|\nabla_h(\psi - z_h)\|_\Omega^2.
  \end{equation*}
  Combining the previous identities finally proves~\eqref{eq:abs-est}.
\end{proof}

\begin{thm}[Reliability] \label{th:reliab}
  Let $\M_h$ be a polytopal mesh as in Section~\ref{sse:dis.fra}.
  Let $u\in H_0^1(\Omega)$ and $\und{u}_h\in\und{U}_{h,0}^{q,p}$ be the unique solutions to Problems~\eqref{eq:poisson} and~\eqref{eq:poisson.d}, respectively.
  Then, for any $u_h^\star \in H^1_0(\Omega)$,
  \begin{equation*}
    \|\nabla_h(u-\mathfrak{p}_h^{p+1}\und{u}_h)\|_{\Omega}
    \leq
    \eta
    \defi
    \left(
    \sum_{T\in\T_h}
    \bigl(
    \eta_{\mathrm{nc},T}^2
    +
    (\eta_{\mathrm{osc},T}+\eta_{\mathrm{sta},T})^2
    \bigr)
    \right)^{\nicefrac12},
  \end{equation*}
  where 
  \begin{align}
    \eta_{\mathrm{nc},T}
    &\defi \|\nabla(u_h^\star-\mathfrak{p}_T^{p+1}\und{u}_T)\|_T, \label{eq:reliab.1}
    \\
    \eta_{\mathrm{osc},T}
    &\defi C_{\mathrm{PF}}(\varrho_T)\frac{h_T}{q+1}\|f-\pi_T^q f\|_T, \label{eq:reliab.2}
    \\
    \eta_{\mathrm{sta},T}
    &\defi
    C_{\mathrm{PF}}^\partial(q,\varrho_T)\left(\frac{h_T}{q+1}\right)^{\nicefrac12}
    \|R_{\F_T}^p\und{u}_T\|_{\partial T}, \label{eq:reliab.3}
  \end{align}
  where the boundary operator $R^p_{\F_T}$ is defined in~\eqref{eq:RFT.def}, and the multiplicative constants $C_{\mathrm{PF}}$ and $C_{\mathrm{PF}}^\partial$ are defined in Theorem~\ref{th:poin-frie}.
\end{thm}
\begin{proof}
  Let $\mathcal{R}\defi\mathcal{R}(\mathfrak{p}_h^{p+1}\und{u}_h)$ denote the residual corresponding to $\mathfrak{p}^{p+1}_h\und{u}_h\in\pol^{p+1}(\T_h)$.
  By Lemma~\ref{le:abs-est}, for any $u_h^\star\in H_0^1(\Omega)$, there holds
  \begin{equation} \label{eq:abstract}
    \|\nabla_h(u-\mathfrak{p}_h^{p+1}\und{u}_h)\|_\Omega^2
    \le
    \underbrace{
      \|\nabla_h(u_h^\star-\mathfrak{p}_h^{p+1}\und{u}_h)\|_\Omega^2
    }_{\ifed \eta_{\mathrm{nc}}^2}
    +
    \underbrace{
      \left(
      \max_{\substack{\varphi\in H_0^1(\Omega)\\
          |\varphi|_{1,\Omega}=1}}
      \langle\mathcal R,\varphi\rangle_{H^{-1},H_0^1}
      \right)^2
    }_{\ifed \eta_{\mathrm{res}}^2}.
  \end{equation}
  One readily verifies that $\eta_{\mathrm{nc}}^2=\sum_{T\in\T_h}\eta_{\mathrm{nc},T}^2$, so let us focus on $\eta_{\mathrm{res}}$.
  Let $\varphi\in H_0^1(\Omega)$ be such that $|\varphi|_{1,\Omega}=1$, and set $\und{\varphi}_h\defi\und{I}_h^{q,p}\varphi$. Note that $\und{\varphi}_h\in\und{U}^{q,p}_{h,0}$, hence $\und{\varphi}_h$ is a valid test function for Problem~\eqref{eq:poisson.d}.
  Starting from~\eqref{eq:res.def}, and performing an element-wise integration by parts, it first comes
  \begin{equation*}
    \langle\mathcal R,\varphi\rangle_{H^{-1},H^1_0}
    =
    \sum_{T\in\T_h}
    \left(
    \int_T (f+\laplace \mathfrak{p}_T^{p+1}\und{u}_T)\varphi
    -
    \int_{\partial T}
    \nabla \mathfrak{p}_T^{p+1}\und{u}_{T\mid\partial T}\cdot\mathrm{n}_{\partial T}\,\varphi_{\mid\partial T}
    \right)
    =\mathfrak{t}_1+\mathfrak{t}_2,
  \end{equation*}
  where we have set
  \[\mathfrak{t}_1\defi\sum_{T\in\T_h}\int_T (f+\laplace \mathfrak{p}_T^{p+1}\und{u}_T)(\varphi-\varphi_T)\]
  and
  \[\mathfrak{t}_2\defi\sum_{T\in\T_h}\left(\int_T (f+\laplace \mathfrak{p}_T^{p+1}\und{u}_T)\varphi_T-\int_{\partial T}\nabla \mathfrak{p}_T^{p+1}\und{u}_{T\mid\partial T}\cdot\mathrm{n}_{\partial T}\,\varphi_{\mid\partial T}\right).\]
  Since, for any $T\in\T_h$, $\varphi_T=\pi^q_T\varphi$ and $\laplace\mathfrak{p}_T^{p+1}\und{u}_T\in\pol^q(T)$ (recall that $q\geq\max(0,p-1)$), we infer that
  \[\mathfrak{t}_1=\sum_{T\in\T_h}\int_Tf(\varphi-\pi_T^q\varphi)=\sum_{T\in\T_h}\int_T(f-\pi_T^qf)(\varphi-\pi_T^q\varphi).\]
  Turning to $\mathfrak{t}_2$, there holds
  \begin{align*}
    \sum_{T\in\T_h}
    \int_T (f+\laplace \mathfrak{p}_T^{p+1}\underline u_T)\,\varphi_T
    &\underset{\eqref{eq:poisson.d}}{=}\sum_{T\in\T_h}\left(\mathrm{b}_T(\und{u}_T,\und{\varphi}_T)+\int_T\laplace \mathfrak{p}_T^{p+1}\underline u_T\,\varphi_T\right)\\
    &\underset{\eqref{eq:bT}}{=}\sum_{T\in\T_h}\left(\int_T\nabla\mathfrak{p}_T^{p+1}\und{u}_T\cdot\nabla\mathfrak{p}_T^{p+1}\und{\varphi}_T+\int_T\laplace \mathfrak{p}_T^{p+1}\underline u_T\,\varphi_T+\mathrm{s}_T(\und{u}_T,\und{\varphi}_T)\right)\\
    &\underset{\eqref{eq:pT}}{=}\sum_{T\in\mathcal T_h}\left(
    \int_{\partial T}
    \nabla \mathfrak{p}_T^{p+1}\und{u}_{T\mid\partial T}\cdot\mathrm{n}_{\partial T}\,\varphi_{\F_T}
    +
    \mathrm{s}_T(\und{u}_T,\und{\varphi}_T)
    \right).
  \end{align*}
  Since, for any $T\in\T_h$, $\varphi_{\F_T}=\pi^p_{\F_T}\varphi$ and $\nabla\mathfrak{p}_T^{p+1}\und{u}_{T\mid\partial T}\cdot\mathrm{n}_{\partial T}\in\pol^p(\F_T)$, we readily infer that
  \[\mathfrak{t}_2=\sum_{T\in\T_h}\mathrm{s}_T(\und{u}_T,\und{\varphi}_T).\]
  Gathering the results, we obtain
  \begin{align*}
    \langle\mathcal R,\varphi\rangle_{H^{-1},H^1_0}
    &=
    \sum_{T\in\mathcal T_h}
    \Bigl(
    \int_T (f-\pi_T^q f)(\varphi-\pi_T^q\varphi)
    +
    \mathrm{s}_T(\und{u}_T,\und{\varphi}_T)
    \Bigr).
  \end{align*}
  Leveraging the relation~\eqref{eq:sT.RFT} between the local stabilization and the boundary operator, there holds
  \begin{equation*}
    \mathrm{s}_T(\und{u}_T,\und{\varphi}_T)=\int_{\partial T}R^p_{\F_T}\und{u}_T(\varphi_{\F_T}-\pi^p_{\F_T}\varphi_T)=\int_{\partial T}R^p_{\F_T}\und{u}_T(\varphi-\pi^q_T\varphi),
  \end{equation*}
  where the last identity results from the fact that $R^p_{\F_T}\und{u}_T\in\pol^p(\F_T)$.
  We finally infer that
  \begin{equation*}
    \langle\mathcal R,\varphi\rangle_{H^{-1},H^1_0}
    =
    \sum_{T\in\mathcal T_h}
    \Bigl(
    \int_T (f-\pi_T^q f)(\varphi-\pi_T^q\varphi)
    +
    \int_{\partial T}R^p_{\F_T}\und{u}_T(\varphi-\pi^q_T\varphi)
    \Bigr).
  \end{equation*}
  Two applications of the Cauchy--Schwarz inequality, combined with the $hq$-approximation results~\eqref{eq:pf-bulk} and~\eqref{eq:pf-trace}, then yields
  \begin{equation*}
    \langle\mathcal R,\varphi\rangle_{H^{-1},H^1_0}\leq\sum_{T\in\T_h}(\eta_{\mathrm{osc},T}+\eta_{\mathrm{sta},T})|\varphi|_{1,T}.
  \end{equation*}
  Applying once again the Cauchy--Schwarz inequality, and using that $|\varphi|_{1,\Omega}=1$, we infer that
  \begin{equation*}
    \eta_{\mathrm{res}}^2\leq\sum_{T\in\T_h}(\eta_{\mathrm{osc},T}+\eta_{\mathrm{sta},T})^2.
  \end{equation*}
  Plugging this last estimate into~\eqref{eq:abstract} eventually proves the result.
\end{proof}
\begin{rmk}[Small or numerous faces/edges]
  Remark that the local chunkiness parameter is not directly affected by the presence in the element of faces/edges with much smaller diameter than the element, or by a very large number of them. Therefore, all the estimates in Section~\ref{sse:hho}, whose hidden multiplicative constants actually solely depend on $\varrho$ and $d$, are unaffected by the existence of small or numerous mesh faces/edges. The same carries over to the reliability result of Theorem~\ref{th:reliab}, as soon as the chosen conforming reconstruction $u_h^\star\in H^1_0(\Omega)$ is equally unaffected. This last requirement will be violated by our choice of conforming reconstruction, based on an Oswald-type node-averaging operator (see~\eqref{eq:kara-pasc} below, where the hidden multiplicative constant depends on the mesh regularity parameter $\upsilon$ - which is, contrary to $\varrho$, highly sensitive to the presence of small or numerous faces), but one could very well imagine designing a $\upsilon$-robust $u_h^\star$, which would then guarantee the robustness of our estimator in the presence of small or numerous faces/edges.
\end{rmk}

\subsection{Local efficiency of the estimator} \label{sse:effic}

Recall that any polytopal mesh $\M_h=(\T_h,\F_h)$ (as in Section~\ref{sse:dis.fra}) admits a matching simplicial submesh $\mathfrak{M}_h=(\mathfrak{T}_h,\mathfrak{F}_h)$. Given an integer $n\geq 1$, we introduce the node-averaging operator $\mathfrak{I}^n_h:\pol^n(\T_h)\to\pol^n(\mathfrak{T}_h)\cap H^1_0(\Omega)$ defined as follows: for any $v_h\in\pol^n(\T_h)$, and any Lagrange node $N$ of $\mathfrak{T}_h$, we set
\begin{equation} \label{eq:oswald}
  \mathfrak{I}^n_h(v_h)(N)\defi\begin{cases}\frac{1}{\car(\mathfrak{T}_N)}\sum_{\tau\in\mathfrak{T}_N}v_{h\mid\tau}(N)\quad&\text{if }N\in\Omega,\\
  0\quad&\text{if }N\in\partial\Omega,\end{cases}
\end{equation}
where $\mathfrak{T}_N\subset\mathfrak{T}_h$ collects the subsimplices whose closure contains $N$.
We assume that the following local $hn$-approximation result is valid: for any $v_h\in\pol^n(\T_h)$, and all $T\in\T_h$, there holds
\begin{equation} \label{eq:kara-pasc}
  \|\nabla(\mathfrak{I}^n_h(v_h)-v_h)\|_T^2\lesssim n^2\sum_{F\in\F_{\mathcal{V},T}}h_F^{-1}\|\llbracket v_h\rrbracket_F\|_F^2,
\end{equation}
where $\F_{\mathcal{V},T}$ is defined in~\eqref{eq:TVT.FVT}, and the notation $\llbracket{\bullet}\rrbracket_F$ refers to the jump of ${\bullet}$ across $F$ when $F\in\F_h^{\rm i}$, and to ${\bullet}$ itself when $F\in\F_h^{\rm b}$.

\begin{rmk}[On the validity of~\eqref{eq:kara-pasc}]
  The $h$-version of~\eqref{eq:kara-pasc} has first been established on simplicial meshes in~\cite[Thm.~2.2]{KaPas:03}. Its extension to polytopal meshes has, in turn, been discussed in~\cite[Sec.~5.5.2]{DPErn:12} (therein for a variant in $L^2$-norm). It crucially hinges on the fact that, given $F\in\F_h$, there holds $h_\sigma\geq\upsilon^2 h_F$ for any $\sigma\in\mathfrak{F}_F\defi\{\sigma\in\mathfrak{F}_h\mid\sigma\subset F\}$. Turning to the $hn$-version, it has been proven in 2D on triangles and parallelograms in~\cite[Prop.~5.2]{HSWih:07}, and in any dimension on parallelotopes in~\cite[Lem.~3.2 \& Rem.~3.2]{BuErn:07}. Building on~\cite[Prop.~5.2]{HSWih:07} and leveraging, as in~\cite[Sec.~5.5.2]{DPErn:12}, the existence of the simplicial submesh, one can readily infer the validity of~\eqref{eq:kara-pasc} on polytopes in 2D. In 3D, we will assume that it remains true. 
\end{rmk}

Let us set $H^1_0(\Omega)\ni u_h^\star\defi\mathfrak{I}^{p+1}_h(\mathfrak{p}^{p+1}_h\und{u}_h)$, as defined by~\eqref{eq:oswald}. For this particular choice of (computable) conforming reconstruction, we aim to show the local efficiency of the estimator $\eta$ from Theorem~\ref{th:reliab}. From here on, we will assume the following property on the stabilization: for all $T\in\T_h$,
\begin{equation} \label{eq:ass.stab}
  (p+1)^2h_T^{-1}\|v_{\F_T}-\pi^p_{\F_T}\mathfrak{p}^{p+1}_T\und{v}_T\|_{\partial T}^2\lesssim\mu_\partial|\und{v}_T|_{\mathrm{s},T}^2,
\end{equation}
where the multiplicative constant $\mu_\partial$ may only depend on $p$.

\begin{rmk}[On assumption~\eqref{eq:ass.stab}] \label{re:ass.stab}
  For a choice~\eqref{eq:vem} of stabilization, the assumption~\eqref{eq:ass.stab} is trivially satisfied with $\mu_\partial=(p+1)^2/\gamma_\partial$.
  The assumption~\eqref{eq:ass.stab} is also satisfied for a choice~\eqref{eq:original} of stabilization in the case $q=p+1$. In this latter case, as pointed out in Remark~\ref{re:leh.sch}, $\mathrm{s}_T(\und{v}_T,\und{v}_T)=\gamma_\partial h_T^{-1}\|v_{\F_T}-\pi^p_{\F_T}v_T\|_{\partial T}^2$, and one can prove that~\eqref{eq:ass.stab} holds true with $\mu_\partial=(p+1)^4/\gamma_\partial$. As a matter of fact, invoking the triangle inequality and the $L^2(\partial T)$-boundedness of $\pi^p_{\F_T}$,
  \begin{align*}
    (p+1)h_T^{-\nicefrac12}\|v_{\F_T}-\pi^p_{\F_T}\mathfrak{p}^{p+1}_T\und{v}_T\|_{\partial T}&\leq (p+1)h_T^{-\nicefrac12}\|v_{\F_T}-\pi^p_{\F_T}v_T\|_{\partial T}+(p+1)h_T^{-\nicefrac12}\|\mathfrak{p}^{p+1}_T\und{v}_T-v_T\|_{\partial T}\\
    &\lesssim \frac{(p+1)}{\sqrt{\gamma_\partial}}|\und{v}_T|_{\mathrm{s},T}+(p+1)\|\nabla(\mathfrak{p}^{p+1}_T\und{v}_T-v_T)\|_T,
  \end{align*}
  where the last estimate results from an application of the boundary approximation result of Remark~\ref{re:pz.pf} to $\mathfrak{p}_T^{p+1}\und{v}_T-v_T$ such that $\pi^0_T(\mathfrak{p}_T^{p+1}\und{v}_T-v_T)=0$. Leveraging~\eqref{eq:grad.pT-vT}, and the fact that $(p+1)\leq (p+1)^2$, one finally infers
  \[(p+1)h_T^{-\nicefrac12}\|v_{\F_T}-\pi^p_{\F_T}\mathfrak{p}^{p+1}_T\und{v}_T\|_{\partial T}\lesssim\frac{(p+1)^2}{\sqrt{\gamma_\partial}}|\und{v}_T|_{\mathrm{s},T}.\]
\end{rmk}

\begin{thm}[Local efficiency] \label{th:loc-eff}
  Assume that $f\in\pol^q(\T_h)$. Then, for all $T\in\T_h$,
  \begin{align}
    \eta_{\mathrm{nc},T}
    &\lesssim (p+1)^{\nicefrac12}
    \|\nabla_h(u-\mathfrak{p}_h^{p+1}\und{u}_h)\|_{\mathcal{V},T}
    +\mu_\partial^{\nicefrac12}
    |\und{u}_h|_{\mathrm{s},\mathcal{V},T}, \label{eq:loc-eff.1}
    \\
    \eta_{\mathrm{osc},T}
    &= 0, \label{eq:loc-eff.2}
    \\
    \eta_{\mathrm{sta},T}
    &\lesssim \beta_\partial^{\nicefrac12}(p+1)^{\nicefrac12}
    |\und{u}_T|_{\mathrm{s},T}, \label{eq:loc-eff.3}
  \end{align}
  where, recalling the definition~\eqref{eq:TVT.FVT} of $\T_{\mathcal{V},T}$,
  \[
  \|{\cdot}\|_{\mathcal{V},T}
  \defi
  \|{\cdot}\|_{\mathrm{int}\big(\bigcup_{T'\in\T_{\mathcal{V},T}}\bar{T'}\big)},\qquad
  |\und{v}_h|_{\mathrm{s},\mathcal{V},T}
  \defi
  \left(
  \sum_{T'\in\T_{\mathcal{V},T}}
  |\und{v}_{T'}|_{\mathrm{s},T'}^2
  \right)^{\nicefrac12}.
  \]
\end{thm}
\begin{proof}
  We split the proof into three steps, corresponding to the three parts of the estimator.
  
  \smallskip
  \noindent\underline{Step 1:}
  Starting from the definition~\eqref{eq:reliab.1} of $\eta_{\mathrm{nc},T}$, substituting therein $u_h^\star$ by $\mathfrak{I}^{p+1}_h(\mathfrak{p}^{p+1}_h\und{u}_h)$, and invoking~\eqref{eq:kara-pasc}, we first infer that
  \begin{equation} \label{eq:eta.nc.T}
    \eta_{\mathrm{nc},T}^2\lesssim (p+1)^2\sum_{F\in\F_{\mathcal{V},T}}h_F^{-1}\|\llbracket\mathfrak{p}^{p+1}_h\und{u}_h\rrbracket_F\|_F^2.
  \end{equation}
  Since $u\in H_0^1(\Omega)$, there holds $\llbracket u\rrbracket_F=0$ a.e.~on $F$ for all $F\in\mathcal F_h$. Similarly, since $\und{u}_h\in\und{U}^{q,p}_{h,0}$, there holds $\llbracket u_F\rrbracket_F\equiv 0$ for all $F\in\F_h$. As a consequence, for all $F\in\F_h$, a.e.~on $F$,
  \[\llbracket\mathfrak{p}_h^{p+1}\und{u}_h\rrbracket_F=\llbracket\mathfrak{p}_h^{p+1}\und{u}_h-u\rrbracket_F=\llbracket\mathfrak{p}_h^{p+1}\und{u}_h-u_F\rrbracket_F.\]
  For all $F\in\F_{\mathcal{V},T}$, adding and subtracting $\pi_F^p\llbracket\mathfrak{p}_h^{p+1}\und{u}_h\rrbracket_F$, it comes
  \begin{align*}
    \|\llbracket\mathfrak{p}_h^{p+1}\und{u}_h\rrbracket_F\|_F
    &\underset{\phantom{\eqref{eq:pf-trace}}}{\le}
    \|\llbracket\mathfrak{p}_h^{p+1}\und{u}_h-u\rrbracket_F
    -
    \pi_F^p\llbracket\mathfrak{p}_h^{p+1}\und{u}_h-u\rrbracket_F\|_F
    +
    \|\pi_F^p\llbracket\mathfrak{p}_h^{p+1}\und{u}_h-u_F\rrbracket_F\|_F
    \\
    &\underset{\phantom{\eqref{eq:pf-trace}}}{\le}
    \sum_{T'\in\mathcal T_F}\left(
    \|(\mathfrak{p}_{T'}^{p+1}\und{u}_{T'}-u)
    -
    \pi_F^p(\mathfrak{p}_{T'}^{p+1}\und{u}_{T'}-u)\|_F
    +
    \|\pi_F^p(\mathfrak{p}_{T'}^{p+1}\und{u}_{T'}-u_F)\|_F\right)
    \\
    &\underset{\phantom{\eqref{eq:pf-trace}}}{\le}
    \sum_{T'\in\mathcal T_F}\left(
    \|(\mathfrak{p}_{T'}^{p+1}\und{u}_{T'}-u)
    -
    \pi_{T'}^p(\mathfrak{p}_{T'}^{p+1}\und{u}_{T'}-u)\|_F
    +
    \|\pi_F^p\mathfrak{p}_{T'}^{p+1}\und{u}_{T'}-u_F\|_F\right)
    \\
    &\underset{\eqref{eq:pf-trace}}{\lesssim}
    \sum_{T'\in\mathcal T_F}\left(
    \left(\frac{h_{T'}}{p+1}\right)^{\nicefrac12}
    \|\nabla(\mathfrak{p}_{T'}^{p+1}\und{u}_{T'}-u)\|_{T'}
    +
    \|\pi_F^p\mathfrak{p}_{T'}^{p+1}\und{u}_{T'}-u_F\|_F\right),
  \end{align*}
  where the passage from the second to the third line hinges on the fact that
  \[\|w-\pi^p_Fw\|_F=\min_{z\in\pol^p(F)}\|w-z\|_F\leq\|w-[\pi^p_{T'}w]_{\mid F}\|_F.\]
  Squaring, multiplying by $h_F^{-1}$, and summing over $F\in\F_{\mathcal{V},T}$, one gets
  \begin{align*}
    \sum_{F\in\F_{\mathcal{V},T}}h_F^{-1}\|\llbracket\mathfrak{p}^{p+1}_h\und{u}_h\rrbracket_F\|_F^2&\underset{\phantom{\eqref{eq:geo.bnd}}}{\lesssim}\sum_{F\in\F_{\mathcal{V},T}}h_F^{-1}\sum_{T'\in\mathcal T_F}\left(
    \frac{h_{T'}}{p+1}
    \|\nabla(\mathfrak{p}_{T'}^{p+1}\und{u}_{T'}-u)\|_{T'}^2
    +
    \|\pi_F^p\mathfrak{p}_{T'}^{p+1}\und{u}_{T'}-u_F\|_F^2\right)
    \\
    &\underset{\eqref{eq:geo.bnd}}{\lesssim}\sum_{F\in\F_{\mathcal{V},T}}\sum_{T'\in\mathcal T_F}\left(
    \frac{1}{p+1}
    \|\nabla(\mathfrak{p}_{T'}^{p+1}\und{u}_{T'}-u)\|_{T'}^2
    +h_{T'}^{-1}
    \|\pi_F^p\mathfrak{p}_{T'}^{p+1}\und{u}_{T'}-u_F\|_F^2\right)
    \\
    &\underset{\phantom{\eqref{eq:geo.bnd}}}{\lesssim}\sum_{T'\in\T_{\mathcal{V},T}}\sum_{F\in\F_{T'}}\left(
    \frac{1}{p+1}
    \|\nabla(\mathfrak{p}_{T'}^{p+1}\und{u}_{T'}-u)\|_{T'}^2
    +h_{T'}^{-1}
    \|\pi_F^p\mathfrak{p}_{T'}^{p+1}\und{u}_{T'}-u_F\|_F^2\right)
    \\
    &\underset{\eqref{eq:geo.bnd}}{\lesssim}
    \frac{1}{p+1}
    \|\nabla_h(\mathfrak{p}_h^{p+1}\und{u}_h-u)\|_{\mathcal{V},T}^2
    +\sum_{T'\in\T_{\mathcal{V},T}}h_{T'}^{-1}
    \|\pi_{\F_{T'}}^p\mathfrak{p}_{T'}^{p+1}\und{u}_{T'}-u_{\F_{T'}}\|_{\partial T'}^2.
  \end{align*}
  Therefore, recalling~\eqref{eq:eta.nc.T}, and invoking the assumption~\eqref{eq:ass.stab} on the stabilization, we infer that
  \[\eta_{\mathrm{nc},T}^2\lesssim (p+1)\|\nabla_h(\mathfrak{p}_h^{p+1}\und{u}_h-u)\|_{\mathcal{V},T}^2+\mu_\partial|\und{u}_h|_{\mathrm{s},\mathcal{V},T}^2.\]
  This proves~\eqref{eq:loc-eff.1}.

  \smallskip
  \noindent\underline{Step 2:}
  Since $f\in\pol^q(\T_h)$, it can be readily seen from the definition~\eqref{eq:reliab.2} of $\eta_{\mathrm{osc},T}$ that $\eta_{\mathrm{osc},T}=0$, thereby proving~\eqref{eq:loc-eff.2}.
  
  \smallskip
  \noindent\underline{Step 3:}
  Starting from the definition~\eqref{eq:reliab.3} of $\eta_{\mathrm{sta},T}$, and leveraging the relation~\eqref{eq:sT.RFT} between the boundary operator and the stabilization, we first infer that
  \[\eta_{\mathrm{sta},T}^2\lesssim\frac{h_T}{q+1}\|R^p_{\F_T}\und{u}_T\|_{\partial T}^2=\frac{h_T}{q+1}\mathrm{s}_T\big(\und{u}_T,(0,R^p_{\F_T}\und{u}_T)\big)\leq\frac{h_T}{q+1}|\und{u}_T|_{\mathrm{s},T}|(0,R^p_{\F_T}\und{u}_T)|_{\mathrm{s},T},\]
  where the last step is a mere application of the Cauchy--Schwarz inequality.
  Invoking~\eqref{eq:r1.bnd}, it comes
  \[\eta_{\mathrm{sta},T}^2\lesssim\frac{h_T}{q+1}|\und{u}_T|_{\mathrm{s},T}\beta_\partial^{\nicefrac12}(p+1)h_T^{-\nicefrac12}\|R^p_{\F_T}\und{u}_T\|_{\partial T},\]
  which implies, by definition of $\eta_{\mathrm{sta},T}$, that
  \[\eta_{\mathrm{sta},T}\lesssim\beta_\partial^{\nicefrac12}\frac{p+1}{(q+1)^{\nicefrac12}}|\und{u}_T|_{\mathrm{s},T},\]
  yielding, since $q+1\geq\max(1,p)$, the desired result~\eqref{eq:loc-eff.3}.
\end{proof}
At the global level, efficiency is established leveraging the geometric property $\max_{T\in\T_h}(\car(\T_{\mathcal{V},T}))\lesssim 1$ (see \cite[Prop.~4.5]{DPDro:20}).
There holds
\begin{equation} \label{eq:lower.bnd}
  \eta \lesssim
  (p+1)^{\nicefrac12}\|\nabla_h(u-\mathfrak{p}_h^{p+1}\und{u}_h)\|_\Omega
  +\big(\mu_\partial+\beta_\partial(p+1)\big)^{\nicefrac12}|\und{u}_h|_{\mathrm{s},h},
\end{equation}
where we have set $\displaystyle|\und{v}_h|_{\mathrm{s},h}\defi\left(\sum_{T\in\T_h}\mathrm{s}_T(\und{v}_T,\und{v}_T)\right)^{\nicefrac12}$.

\begin{rmk}[Optimality in $p$] \label{re:optim.p}
  Assume that $q=p+1$ and that the stabilization is given by~\eqref{eq:original}. Further assume that $\gamma_\partial\in\{p+1,(p+1)^2\}$. We then know from Remark~\ref{re:scaling} that the resulting method satisfies a 1/2-order $p$-suboptimal energy-norm $hp$-a priori error estimate.
  From Remark~\ref{re:leh.sch}, we also know that Theorem~\ref{th:reliab} is valid with $\eta_{\mathrm{sta},T}=C_{\mathrm{PF}}^\partial(q,\varrho_T)(\gamma_\partial/(q+1))^{\nicefrac12}|\und{u}_T|_{\mathrm{s},T}$, which implies the following upper bound on the discretization error:
  \[\|\nabla_h(u-\mathfrak{p}_h^{p+1}\und{u}_h)\|_\Omega+|\und{u}_h|_{\mathrm{s},h}\lesssim\left(\frac{p+1}{\gamma_\partial}\right)^{\nicefrac12}\eta.\]
  On the other hand, for this choice of stabilization, the assumption~\eqref{eq:ass.stab} is satisfied with $\mu_\partial=(p+1)^4/\gamma_\partial$ (cf.~Remark~\ref{re:ass.stab}).
  From~\eqref{eq:lower.bnd}, and the fact that $\beta_\partial=\gamma_\partial/(p+1)^2$ (cf.~Remark~\ref{re:leh.sch}), we then infer that
  \[\eta\lesssim\max\left((p+1)^{\nicefrac12},\big((p+1)^4/\gamma_\partial+\gamma_\partial/(p+1)\big)^{\nicefrac12}\right)\big(\|\nabla_h(u-\mathfrak{p}_h^{p+1}\und{u}_h)\|_\Omega+|\und{u}_h|_{\mathrm{s},h}\big).\]
  A choice $\gamma_\partial=p+1$ yields a $p$-optimal upper bound and a $3/2$-order $p$-suboptimal lower bound on the discretization error, whereas a choice $\gamma_\partial=(p+1)^2$ yields a $1/2$-order $p$-superoptimal upper bound and a $1$-order $p$-suboptimal lower bound.
  These results shall be compared with~\cite[Thms.~5.5-5.6]{DoErn:26} on simplices (therein, $\gamma_\partial=(p+1)^2$), where a different strategy than node-averaging is advocated to handle the non-conformity error.
  Note that $3/2$-order $p$-suboptimality is state-of-the-art for residual estimators based on node-averaging in the conforming finite element setting, and is considered to be sharp.
\end{rmk}

\section*{Acknowledgments}

The authors warmly thank Serge Nicaise (UPHF, France) for stimulating and fruitful discussions on the subject of this article.
The work of the authors is supported by the Agence Nationale de la Recherche (ANR) under the PRCE grant HIPOTHEC (ANR-23-CE46-0013).
The first two authors also acknowledge support from the CDP C2EMPI and are grateful to the French State under the France-2030 programme, the University of Lille, the Initiative of Excellence of the University of Lille, and the European Metropolis of Lille for funding the R-CDP-24-004-C2EMPI project.

\bibliographystyle{alpha} 
{\small
\bibliography{references}
}

\appendix

\section{Hyperspherical coordinates} \label{ap:hyper}

We collect in this appendix some basic facts about hyperspherical coordinates.

\begin{defin}[Hyperspherical coordinates]
  For any $x\in\R^d\setminus\{0\}$, the corresponding hyperspherical coordinates are defined by
  \[(r,\omega) \defi (|x|,x/|x|)\in\R_+^\ast\times\S^{d-1}.\]
\end{defin}
\noindent
Any $\omega\in\S^{d-1}$ can be represented (not necessarily in a unique manner) by the data of $d-1$ angles, say $(\theta_1,\ldots,\theta_{d-2},\theta_{d-1})\in[0,\pi]^{d-2}\times[0,2\pi)$.
In turn, any $x\in\R^d\setminus\{0\}$ such that $x=r\omega$ can be represented by the data of $(r,\theta_1,\ldots,\theta_{d-2},\theta_{d-1})\in\R_+^*\times[0,\pi]^{d-2}\times[0,2\pi)$, and one can introduce the local (to $x$) hyperspherical (orthonormal) basis $(e_r, e_{\theta_1}, \ldots, e_{\theta_{d-1}})$ of $\R^d$.

Let $\Phi_\omega:[0,\pi]^{d-2}\times[0,2\pi)\to\S^{d-1}$ denote the mapping $(\theta_1,\ldots,\theta_{d-1})\mapsto\omega$. Up to slightly adapting its (co-)domain, $\Phi_\omega$ is a $C^1$-diffeomorphism.
Let $\zeta:\S^{d-1}\to\R$ and $\til{\zeta}\defi\zeta\circ\Phi_\omega$.
Then, there holds
\begin{equation} \label{eq:grad.om}
  \nabla\zeta=\sum_{i=1}^{d-1}\frac{1}{\prod_{j=1}^{i-1}\sin\theta_j}[\partial_{\theta_i}\til{\zeta}]e_{\theta_i}.
\end{equation}
Let now $\Phi:\R_+^*\times[0,\pi]^{d-2}\times[0,2\pi)\to\R^d\setminus\{0\}$ denote the mapping $(r,\theta_1,\ldots,\theta_{d-1})\mapsto x=r\omega$.
Again, up to slightly adapting its (co-)domain, $\Phi$ is a $C^1$-diffeomorphism.
Let $\xi:\R^d\setminus\{0\}\to\R$ and $\til{\xi}\defi\xi\circ\Phi$. Then, there holds
\[
\nabla\xi=\partial_r\til{\xi}e_r+\sum_{i=1}^{d-1}\frac{1}{r\prod_{j=1}^{i-1}\sin\theta_j}[\partial_{\theta_i}\til{\xi}]e_{\theta_i}.
\]
Remark that $\Phi(1,\cdot)\equiv\Phi_\omega$. Let $\zeta:\S^{d-1}\to\R$ be such that $\zeta\circ\Phi_{\omega}=\xi\circ\Phi(1,\cdot)$. We next set $\nabla_\omega\xi\defi\nabla\zeta$, where $\nabla\zeta$ is computed according to~\eqref{eq:grad.om}.
Since $\til{\zeta}=\til{\xi}(1,\cdot)$, there holds $\partial_{\theta_i}\til{\zeta}=\partial_{\theta_i}\til{\xi}$, therefore $\nabla_\omega\xi$ is the projection of $r\nabla\xi$ onto the subspace $\spa\{e_{\theta_1}, \dots, e_{\theta_{d-1}}\}$. It satisfies $\nabla_{\omega}\xi= r\nabla\xi-r\partial_r\til{\xi}e_r$.
For the sake of simplicity, when the context is unambiguous, we abuse the notation by writing $\partial_r\xi$ in place of $\partial_r\til{\xi}$, so that the radial component of $\nabla\xi$ is given by $\partial_r\xi$ and its angular component by $\frac{1}{r}\nabla_\omega\xi$.

\begin{prop}[Change of variables, hyperspherical coordinates] \label{pr:hyper}
  For any $v \in L^1(\R^d)$,
  \[\int_{\R^d} v(x)\,\d x = \int_{\S^{d-1}}\int_0^{\infty}v(r\omega)\,r^{d-1}\,\d r\,\d s_\omega,\]
  where $\d s_\omega$ denotes the surface measure on the unit hypersphere $\S^{d-1}$.
\end{prop}
\begin{proof}
  The proof follows that of~\cite[Thm.~7.2.1]{LeGal:06}.
  For $A\in\mathcal{B}(\S^{d-1})$, define
  \[\Gamma(A)\defi\{r\omega:\, r\in[0,1],\ \omega\in A\},
  \qquad
  \varpi_d(A)\defi d\,\lambda_d(\Gamma(A)),\]
  where $\lambda_d$ denotes the Lebesgue measure on $\R^d$.
  Then, $\varpi_d$ is a finite positive measure on $\S^{d-1}$, invariant under orthogonal transformations.
  Let $\d s_\omega\defi\varpi_d(\d\omega)$ and define the measure $\mu_d$ on $\R^d\setminus\{0\}$ by
  \[\mu_d(B)\defi\int_0^\infty\int_{\S^{d-1}}\mathds{1}_B(r\omega)\,r^{d-1}\,\d s_\omega\,\d r,
  \qquad
  B\in\mathcal{B}(\R^d\setminus\{0\}).\]
  It suffices to show that $\mu_d=\lambda_d$.
  Let
  \[B\defi\{x\in\R^d\setminus\{0\}:\ a<|x|\leq b,\ x/|x|\in A\},
  \qquad
  0<a<b.\]
  Then,
  \[\mu_d(B)=\varpi_d(A)\int_a^b r^{d-1}\,\d r=\frac{b^d-a^d}{d}\,\varpi_d(A).\]
  Let $\alpha\defi a/b$, and define
  \[\Gamma_n(A)\defi\{r\omega:\ \alpha^{n+1}<r\le\alpha^n,\ \omega\in A\}.\]
  Since $\lambda_d(\Gamma_n(A))=\alpha^{nd}\lambda_d(\Gamma_0(A))$, we obtain
  \[\lambda_d(\Gamma(A))
  =
  \sum_{n=0}^\infty\lambda_d(\Gamma_n(A))
  =
  \frac{1}{1-\alpha^d}\lambda_d(\Gamma_0(A)).\]
  Hence,
  \[\lambda_d(\Gamma_0(A))
  =
  \frac{1-\alpha^d}{d}\,\varpi_d(A),
  \qquad\lambda_d(B)
  =
  b^d\lambda_d(\Gamma_0(A))
  =
  \frac{b^d-a^d}{d}\,\varpi_d(A)
  =
  \mu_d(B).\]
  Since such sets generate $\mathcal B(\R^d\setminus\{0\})$, we conclude that $\mu_d=\lambda_d$.
\end{proof}

\section{Technical lemmas} \label{ap:technical}

\begin{lem}[Cut-off] \label{le:cut-off}
  Define $\eta: \R \rightarrow[0,1]$ by 
  \[\eta(x) \defi \begin{cases} \eta(-x) &\text{ if } x < 0 \\ 1 &\text{ if } 0 \leq x \leq \frac12 \\
    16x^3 - 36x^2 + 24x - 4 &\text{ if } \frac12 < x < 1 \\ 0 &\text{ if } 1 \leq x
  \end{cases}.\]
  Then, $\eta$ has the following properties:
  \begin{enumerate}
    \item $\eta \in \mathcal{C}^1(\R)$;
    \item $\Vert \eta \Vert_{L^\infty(\R)} = 1$;
    \item $\Vert \eta'\Vert_{L^\infty(\R)} = 3$.
  \end{enumerate}
\end{lem}

We remind the reader of the notation $\Box(x_0,\delta)\defi x_0+(-\delta,\delta)^d$ for $x_0\in\R^d$ and $\delta>0$.
\begin{prop}[Extension of $H^1$ functions] \label{pr:extension}
  Let $X$ be a bounded subset of $\R^d$ that is star-shaped with respect to a ball $B(x_0,\varrho h_X)$ for some $\varrho\in(0,\frac12]$. Let $(r,\omega)$ denote the hyperspherical coordinates system centered at $x_0$.
  Let $R:\S^{d-1}\to\R_+^*$ denote the radial representation of $\partial X$ in the latter system.
  Recall the definition of the cut-off function $\eta$ from Lemma~\ref{le:cut-off}.
  Now, define the linear extension mapping $E:H^1(X)\to H^1\big(\Box(x_0,2h_X)\big)$ as follows: for any $v\in H^1(X)$,
  \[E(v)(r\omega) \defi 
  \begin{cases}
    v(r \omega) & \text{ if }0 < r \le R(\omega), \\
    \eta(\phi(r\omega))\,v(\psi(r\omega)\omega) & \text{ if }R(\omega) < r < \frac{3}{2} h_X, \\
    0 & \text{ if }\frac{3}{2} h_X \leq r,
  \end{cases}\]
  where 
  \[\phi(r\omega) \defi \frac{r - R(\omega)}{\frac{3}{2} h_X - R(\omega)}, \qquad \psi(r\omega) \defi R(\omega) -\frac{\varrho h_X}{2}\phi(r\omega).\]
  Then, the following holds true:
  \begin{enumerate}
    \item $E(v) \equiv 0$ in $\bar{\Box(x_0,2h_X)} \setminus \Box(x_0,\frac{3}{2} h_X)$;
    \item Let us set $C_{{\rm ext},0}(\varrho)\defi\big(3\varrho^{-1}\big)^d$, as well as $C_{{\rm ext},1}(\varrho)\defi 72 \,C_{{\rm ext},0}(\varrho)\big(1+\varrho^{-2}C_{\rm gra}^2(\varrho)\big)$ and $C_{{\rm ext},1}'(\varrho)\defi 2 \,C_{{\rm ext},0}(\varrho)\big(d+(1+\varrho^{-1})^2C_{\rm gra}^2(\varrho)\big)$, where $C_{\rm gra}(\varrho)$ is defined in Proposition~\ref{pr:grad}. There holds
      \begin{equation} \label{eq:ext-l2}
        \|E(v)\|_{\Box(x_0,2h_X)}^2
	\le
	\big(1+C_{{\rm ext},0}(\varrho)\big)\|v\|_{X}^2,
      \end{equation}
      and
      \begin{equation} \label{eq:ext-h1}
        |E(v)|_{1,\Box(x_0,2h_X)}^2
	\le
	C_{{\rm ext},1}(\varrho) h_X^{-2}\|v\|_{X}^2 
        + \big(1+C_{{\rm ext},1}'(\varrho)\big)|v|_{1,X}^2.
      \end{equation}
  \end{enumerate}
\end{prop}
\begin{proof}
  It is clear that $E(v)\equiv 0$ outside of the open ball $B(x_0,\frac{3}{2}h_X)$, in particular in $\bar{\Box(x_0,2h_X)} \setminus \Box(x_0,\frac{3}{2} h_X)$. Let us now prove the stability bounds.
  Set $\mathcal{L}_r\defi\big\{ r\omega : R(\omega)<r< \frac{3}{2}h_X,\ \omega \in \S^{d-1}\big\}$.
  
  \underline{$L^2$-norm:} Let us first estimate the $L^2$-norm of the extension.
  Recall the above definition of $E(v)$. By Proposition~\ref{pr:hyper}, we infer
  \[\|E(v)\|_{\Box(x_0,2h_X)}^2
  =\|v\|_{X}^2+
  \int_{\mathcal{L}_r}|\eta(\phi(r\omega))|^2|v(\psi(r\omega)\omega)|^2
  \, r^{d-1} \d r \, \d s_\omega.\]
  Since $|\eta|\le1$, it comes
  \[\|E(v)\|_{\Box(x_0,2h_X)}^2
  \le
  \|v\|_{X}^2
  +
  \int_{\mathcal{L}_r}
  |v(\psi(r\omega)\omega)|^2
  r^{d-1} \d r \, \d s_\omega .\]
  For fixed $\omega$, we perform the change of variable $t=\psi(r\omega)$, for which
  \[\d r=-\frac{3h_X-2R(\omega)}{\varrho h_X}\,\d t.\]
  Letting $\mathcal{L}_t\defi\big\{ t\omega : R(\omega)-\frac{\varrho h_X}{2}<t< R(\omega),\ \omega \in \S^{d-1}\big\}$, there holds
  \[\int_{\mathcal{L}_r}
  |v(\psi(r\omega)\omega)|^2
  r^{d-1} \d r \, \d s_\omega=\int_{\mathcal{L}_t}\frac{3 h_X-2R(\omega)}{\varrho h_X}|v(t\omega)|^2\left(\frac{r}{t}\right)^{d-1}t^{d-1}\d t\,\d s_{\omega}.\]
  On the one hand, since $R(\omega)\geq \varrho h_X$, and $\varrho>0$, we have
  \[\frac{3 h_X-2R(\omega)}{\varrho h_X}\leq\frac{3-2\varrho}{\varrho}\leq\frac{3}{\varrho}.\]
  On the other hand, since $r<\frac32 h_X$ and $t > R(\omega)-\frac{\varrho h_X}{2} \geq \frac{\varrho h_X}{2}$, we also have
  \[\left(\frac{r}{t}\right)^{d-1}\le\left(\frac{3}{\varrho}\right)^{d-1}.\]	
  Therefore, we obtain
  \begin{equation*}
    \int_{\mathcal{L}_r}
    |v(\psi(r\omega)\omega)|^2 r^{d-1} \d r \, \d s_\omega
    \le
    \big(3\varrho^{-1}\big)^d
    \|v\|_{\mathcal{L}_t}^2.
  \end{equation*}
  Since $\mathcal{L}_t\subset X$, we readily infer~\eqref{eq:ext-l2}.
  
  \underline{$H^1$-seminorm:} Let us now estimate the $H^1$-seminorm of the extension. As before,
  \[|E(v)|_{1,\Box(x_0,2h_X)}^2
  =|v|_{1,X}^2+
  \int_{\mathcal{L}_r}|\nabla E(v)(r\omega)|^2
  \, r^{d-1} \d r \, \d s_\omega.\]
  We henceforth focus on the second term of this expression. We have
  \[\nabla(E(v))
  =
  \eta'(\phi)
  \nabla\phi\; v(\psi\omega)
  +
  \eta(\phi)
  \,\Jac[\psi\omega]^\top
  \nabla v(\psi\omega),\]
  where, in the local hyperspherical basis, there holds
  \[\Jac[\psi\omega]^\top =
  \begin{pmatrix}
    \partial_r\psi & 0_{1,d-1} \\
    \frac 1r \nabla_\omega \psi & \frac \psi r I_{d-1,d-1}
  \end{pmatrix}.\]
  Note that $\nabla_\omega\psi=r\nabla\psi-r\partial_r\psi e_r$ is a vector of $\R^d$. However, it shall be understood differently within the expression above.
Therein, it stands for the vector of $\R^{d-1}$ with components those (angular ones) of $\nabla_\omega\psi$ in the local hyperspherical basis (recall that $\nabla_\omega\psi\cdot e_r=0$).
  On the one hand, using $|a+b|^2\le2\big(|a|^2+|b|^2)$, and that $|\eta|\leq 1$ and $|\eta'|\le3$, we obtain
  \[|\nabla(E(v))|^2
  \le
  18\,|\nabla\phi|^2\,|v(\psi\omega)|^2
  +
  2\,\big\|\Jac[\psi\omega]^\top\big\|^2
  \,|\nabla v(\psi\omega)|^2.\]
  Since $|\nabla\phi|^2=|\partial_r\phi|^2+\frac{1}{r^2}|\nabla_\omega\phi|^2$, it comes
  \begin{equation} \label{eq:grad-ext}
    |\nabla(E(v))|^2\le 18\left(|\partial_r\phi|^2+\frac{1}{r^2}|\nabla_\omega\phi|^2\right)|v(\psi\omega)|^2+2\,\big\|\Jac[\psi\omega]^\top\big\|^2\,|\nabla v(\psi\omega)|^2.
  \end{equation}
  On the other hand, using the classical matrix inequality
  \[\|M\| \le \|M\|_{\rm F},
  \qquad
  \|M\|_{\rm F} \defi \sqrt{\mathrm{Tr}(M^\top M)},\]
  we also infer that
  \begin{equation} \label{eq:jacob}
    \big\|\Jac[\psi\omega]^\top\big\|^2
    \le
    |\partial_r \psi|^2
    +
    (d{-}1)\frac{\psi^2}{r^2}
    +
    \frac{1}{r^2}|\nabla_\omega \psi|^2.
  \end{equation}

  Now, remark that $\partial_r\psi=-\frac{\varrho h_X}{2}\partial_r\phi$, and that $\nabla_\omega\psi=\nabla R-\frac{\varrho h_X}{2}\nabla_\omega\phi$.
  Combining the estimates~\eqref{eq:grad-ext} and~\eqref{eq:jacob}, we therefore get
  \begin{align} \label{eq:grad-ext-2}
    \begin{split}
      |\nabla(E(v))|^2
      &\le 18\left(|\partial_r\phi|^2+\frac{1}{r^2}|\nabla_\omega\phi|^2\right)|v(\psi\omega)|^2\\
      &\quad +2\left(\frac{\varrho^2 h_X^2}{4}|\partial_r\phi|^2+(d{-}1)\frac{\psi^2}{r^2}+\frac{1}{r^2}\big|\nabla R-\frac{\varrho h_X}{2}\nabla_\omega\phi\big|^2\right)|\nabla v(\psi\omega)|^2.
    \end{split}
  \end{align}
  Let us now estimate, in $\mathcal{L}_r$, the quantities related to $\phi$.
  First, we have $\partial_r\phi=\frac{1}{\frac32 h_X-R(\omega)}$.
  Since $R(\omega)\leq h_X$, there holds $|\partial_r\phi|\leq 2h_X^{-1}$.
  Next, since $r>R(\omega)$, and $\psi(r\omega)=t<R(\omega)$, there holds $\frac{\psi}{r}\leq 1$.
  Finally,
  \[\nabla_\omega\phi
  =
  -\frac{\frac32 h_X-r}{\left(\frac32 h_X-R(\omega)\right)^2}
  \nabla R,\]
  thus, since $r>R(\omega)$ in $\mathcal{L}_r$, it comes
  \[|\nabla_\omega\phi|\leq\frac{1}{\frac32 h_X-R(\omega)}|\nabla R|,\qquad\big|\nabla R-\frac{\varrho h_X}{2}\nabla_\omega\phi\big|\leq\left(1+\frac{\varrho h_X}{3h_X-2R(\omega)}\right)|\nabla R|,\]
  whence, because $R(\omega)\leq h_X$,
  \[|\nabla_\omega\phi|\leq 2h_X^{-1}|\nabla R|,\qquad\big|\nabla R-\frac{\varrho h_X}{2}\nabla_\omega\phi\big|\leq\big(1+\varrho\big)|\nabla R|.\]
  Leveraging these last estimates to bound the different terms in the right-hand side of~\eqref{eq:grad-ext-2}, we infer
  \[|\nabla(E(v))|^2\leq 72\left(1+\frac{1}{r^2}|\nabla R|^2\right)h_X^{-2}|v(\psi\omega)|^2+2\left(\varrho^2+(d{-}1)+(1+\varrho)^2\frac{1}{r^2}|\nabla R|^2\right)|\nabla v(\psi\omega)|^2.\]
  By Proposition~\ref{pr:grad}, and the fact that $r>R(\omega)\geq\varrho h_X$ in $\mathcal{L}_r$, there holds
  \[\frac{1}{r}|\nabla R|\leq\varrho^{-1}C_{\rm gra}(\varrho),\]
  which yields, owing to the fact that $\varrho^2+(d{-}1)\leq d$,
  \[|\nabla(E(v))|^2\leq 72\left(1+\varrho^{-2}C_{\rm gra}^2(\varrho)\right)h_X^{-2}|v(\psi\omega)|^2+2\left(d+(1+\varrho^{-1})^2C_{\rm gra}^2(\varrho)\right)|\nabla v(\psi\omega)|^2.\]
  Integrating over $\mathcal{L}_r$, performing the change of variable $r\leftarrow t$ (which requires to pay an additional $C_{{\rm ext},0}(\varrho)$ multiplicative factor), and invoking the fact that $\mathcal{L}_t\subset X$, the conclusion follows.
\end{proof}

\begin{lem}[Trigonometric symmetry] \label{le:tri-sym}
  Let
  \[\Phi \in \spa_{\C}\{ e^{i k\cdot \xi} : k\in\Z^d \}\]
  be a real-valued trigonometric polynomial in $d$ variables $\xi\defi(\xi_1,\dots,\xi_d)\in\R^d$.
  Assume that $\Phi$ is symmetric with respect to each hyperplane $\xi_j=\frac{\pi}{2}$, that is,
  \[\Phi(\xi_1,\dots,\tfrac{\pi}{2}-t_j,\dots,\xi_d)
  =\Phi(\xi_1,\dots,\tfrac{\pi}{2}+t_j,\dots,\xi_d)\qquad\forall t_j\in\R, \qquad j=1,\dots,d\]
  (since $\Phi$ is $(2\pi)^d$-periodic, $\Phi$ is also symmetric with respect to each hyperplane $\xi_j=-\frac{\pi}{2}$).
  Then,
  \[\Phi \in
  \spa
  \Big\{f_\ell(\xi)\defi
  \prod_{j=1}^d f_{\ell_j}(\xi_j)
  :\, \ell\in\N^d
  \Big\},\]
  where $f_{\ell_j}(\xi_j)\defi\cos(\ell_j\xi_j)$ if $\ell_j$ is even and $f_{\ell_j}(\xi_j)\defi\sin(\ell_j\xi_j)$ if $\ell_j$ is odd.
\end{lem}
\begin{proof}
  Since $\Phi$ is a real-valued trigonometric polynomial, it can be written as
  \begin{equation} \label{eq:tri.pol}
    \Phi(\xi)
    =
    \sum_{k\in\Z^d}
    c_k e^{i k\cdot \xi},
  \end{equation}
  with coefficients $c_k\in\C$ satisfying $c_{-k}=\bar{c_k}$.
  
  Let $j \in \{1, \dots, d\}$. By symmetry, 
  \[\Phi(\xi_1, \dots, t_j, \dots, \xi_d) = \Phi(\xi_1, \dots, \pi - t_j, \dots, \xi_d) \qquad \forall t_j \in \R.\]
  Thus, 
  \[\sum_{k\in\Z^d}
  c_{k_1, \dots, k_d} e^{i \sum_{\ell \neq j} k_\ell\xi_\ell} e^{i k_j t_j} = \sum_{k\in\Z^d}
  c_{k_1, \dots, k_d} e^{i \sum_{\ell \neq j} k_\ell\xi_\ell} (-1)^{k_j}e^{-i k_j t_j},\]
  which yields, since $(-1)^{k_j}=(-1)^{-k_j}$,
  \[\sum_{k\in\Z^d} e^{i \sum_{\ell \neq j} k_\ell\xi_\ell} e^{i k_j t_j} \big(c_{k_1, \dots, k_d} - (-1)^{k_j} c_{k_1, \dots, -k_j, \dots, k_d}\big) = 0.\]
  Because the basis functions are linearly independent, this implies
  \[c_{k_1, \dots, -k_j, \dots, k_d}=(-1)^{k_j}c_{k_1, \dots, k_d}.\]
  Recalling that $\bar{c_k}=c_{-k}$, and using again that $(-1)^{k_j}=(-1)^{-k_j}$, we infer that
  \[\bar{c_k}=(-1)^{|k|_{l^1}}c_k,\]
  where we remind the reader that $|k|_{l^1}=\sum_{j=1}^d|k_j|$. Therefore, if $|k|_{l^1}$ is even, then $c_k\in\R$, whereas if $|k|_{l^1}$ is odd, then $c_k\in i\R$.
  
  For $x\defi(x_1,\ldots,x_n)\in\R^n$, we let $\underline{x}\defi(x_2,\ldots,x_n)\in\R^{n-1}$. For $\ell\in\N^n$, we also let $\sharp_{\rm odd}(\ell)$ (resp. $\sharp_{\rm pos}(\ell)$) count the number of odd (resp.~positive) components of $\ell$. Starting from~\eqref{eq:tri.pol}, there holds
  \begin{align*}
    \Phi(\xi)
    =
    \sum_{k\in\Z^d}
    c_k e^{i k\cdot \xi}
    &=
    \sum_{\underline{k}\in\Z^{d-1}}e^{i \underline{k}\cdot\underline{\xi}}\left(c_{0\underline{k}}+\sum_{\ell_1\in\N^*}\big(c_{\ell_1\underline{k}}e^{i\ell_1\xi_1}+c_{-\ell_1\underline{k}}e^{-i\ell_1\xi_1}\big)\right)\\
    &=
    \sum_{\underline{k}\in\Z^{d-1}}e^{i \underline{k}\cdot\underline{\xi}}\left(c_{0\underline{k}}+\sum_{\ell_1\in\N^*}2\,i^{\sharp_{\rm odd}(\ell_1)}c_{\ell_1\underline{k}}f_{\ell_1}(\xi_1)\right).
  \end{align*}
  Since $f_0\equiv 1$, we actually have $c_{0\underline{k}}=i^{\sharp_{\rm odd}(0)}c_{0\underline{k}}f_0(\xi_1)$, thus
  \[\Phi(\xi)
  =
  \sum_{\underline{k}\in\Z^{d-1}}e^{i \underline{k}\cdot\underline{\xi}}\sum_{\ell_1\in\N}2^{\sharp_{\rm pos}(\ell_1)}i^{\sharp_{\rm odd}(\ell_1)}c_{\ell_1\underline{k}}f_{\ell_1}(\xi_1).
  \]
  By repeating the above operation $d$ times in total, we infer that
  \[\Phi(\xi)=\sum_{\ell\in\N^d}2^{\sharp_{\rm pos}(\ell)}i^{\sharp_{\rm odd}(\ell)}c_\ell f_\ell(\xi).\]
  Since the sum of two odd integers is even, if $\sharp_{\rm odd}(\ell)$ is even (resp.~odd), then $|\ell|_{l^1}$ is necessarily even (resp.~odd). Therefore, we verify that the multiplicative coefficient $2^{\sharp_{\rm pos}(\ell)}i^{\sharp_{\rm odd}(\ell)}c_\ell$ is always a real number. This concludes the proof.
\end{proof}

\begin{lem}[Decomposition in powers of sines] \label{le:tri-dec}
  Let $p\in\N$, and $\Phi:\R^d\to\R$ such that
  \[\Phi \in
  \spa
  \Big\{f_\ell(\xi)\defi
  \prod_{j=1}^d f_{\ell_j}(\xi_j)
  :\, \ell\in\N^d,\,|\ell|_{l^1}\leq p
  \Big\},\]
  where $f_{\ell_j}(\xi_j)\defi\cos(\ell_j\xi_j)$ if $\ell_j$ is even and $f_{\ell_j}(\xi_j)\defi\sin(\ell_j\xi_j)$ if $\ell_j$ is odd.
  Then,
  \[\Phi \in
  \spa\Big\{\prod_{j=1}^d\sin(\xi_j)^{\ell_j}
  :\;
  \ell\in\N^d,\,|\ell|_{l^1}\leq p
  \Big\}.\]
\end{lem}
\begin{proof}
  Let $j\in\{1,\ldots,d\}$. We prove by induction that, for any $q\in\N$,
  \[\spa\big\{\cos(m_j\xi_j),\sin(n_j\xi_j) : m_j\text{ even},n_j\text{ odd}\in\llbracket0;q\rrbracket\big\}\subseteq S_j^q\defi
  \spa\big\{\sin(\xi_j)^{\ell_j} : \ell_j\in\llbracket0;q\rrbracket\big\}.\]
  For $q=0$ and $q=1$, we trivially have that $1\in S^0_j$ and $1,\sin(\xi_j)\in S^1_j$. Let us now assume, for $q\geq 1$, that the inclusion is true at rank $q$, and prove that it remains true at rank $q+1$. Since $S^q_j\subset S^{q+1}_j$, we only need to show that: (i) if $q$ is even, then $\sin((q+1)\xi_j)\in S^{q+1}_j$; (ii) if $q$ is odd, then $\cos((q+1)\xi_j)\in S^{q+1}_j$.
  Assume that $q$ is even. Using a simple sum-to-product identity, there holds
  \[\sin((q+1)\xi_j)=\sin((q-1)\xi_j)+2\cos(q\xi_j)\sin(\xi_j).\]
  By the induction hypothesis, since $q$ is even, $\sin((q-1)\xi_j)\in S^q_j\subset S^{q+1}_j$ and $\cos(q\xi_j)\in S^q_j$, whence $\cos(q\xi_j)\sin(\xi_j)\in S^{q+1}_j$. The same conclusion can be reached in the case of odd $q$, using this time the sum-to-product identity
  \[\cos((q+1)\xi_j)=\cos((q-1)\xi_j)-2\sin(q\xi_j)\sin(\xi_j).\]
  This proves the claim.
  
  Now, let $\Phi$ be some linear combination of the $f_k$'s for $k\in\N^d$ such that $|k|_{l^1}\leq p$. Since, for all $j\in\{1,\ldots,d\}$, $f_{k_j}\in S^{k_j}_j$, any $f_k$ in the combination belongs to $\spa\Big\{\prod_{j=1}^d\sin(\xi_j)^{\ell_j}:\;\ell\in\N^d,\,|\ell|_{l^1}\leq p\Big\}$. By linearity, we then conclude that $\Phi$ belongs to the same space.
\end{proof}

\begin{lem}[Trigonometric change of variables] \label{le:tri-cov}
  Let $x_0\in\R^d$ and $\delta>0$.
  Let $v \in H^1\big(\Box(x_0,\tfrac{3}{2} \delta)\big)$ and let
  \[
  T : \big(-\tfrac{\pi}{2},\tfrac{\pi}{2}\big)^d \longrightarrow \Box(x_0,2\delta),
  \qquad
  T(\xi) = x \defi x_0+2\delta\bigl(\sin \xi_1, \dots, \sin \xi_d\bigr),
  \]
  be a one-to-one change of variables.  
  Define $\til{\Box}\defi T^{-1}\big(\Box(x_0,\tfrac{3}{2} \delta)\big)\subset\subset\big(-\tfrac{\pi}{2},\tfrac{\pi}{2}\big)^d$ and $V\defi v\circ T:\til{\Box}\to\R$.
  Then, the following estimates hold true:
  \begin{equation} \label{eq:tri-cov-l2}
    \left(\frac{1}{2}\right)^d\|v\|_{\Box(x_0,\tfrac{3}{2} \delta)}^2
    \leq\delta^d
    \|V\|_{\til{\Box}}^2\leq\left(\frac{2}{\sqrt{7}}\right)^d\|v\|_{\Box(x_0,\tfrac{3}{2} \delta)}^2,
  \end{equation}
  and
  \begin{equation} \label{eq:tri-cov-h1}
    \frac{7}{2^{d+2}}
    |v|_{1,\Box(x_0,\tfrac{3}{2} \delta)}^2
    \le\delta^{d-2}
    |V|_{1,\til{\Box}}^2\leq\frac{2^{d+2}}{7^{\nicefrac{d}{2}}}|v|_{1,\Box(x_0,\tfrac{3}{2} \delta)}^2.
  \end{equation}
\end{lem}
\begin{proof}
  There holds $\til{\Box}=\big(-\arcsin(\tfrac34),\arcsin(\tfrac34)\big)^d$.
  We first estimate the $L^2$ norm. By definition of $V$, and by change of variables,
  \begin{equation*}
    \|v\|_{\Box(x_0,\tfrac{3}{2} \delta)}^2
    = \|V \circ T^{-1}\|_{\Box(x_0,\tfrac{3}{2} \delta)}^2
    = \int_{\Box(x_0,\tfrac{3}{2} \delta)}
    |V \circ T^{-1}(x)|^2 \, \d x
    = \int_{\til{\Box}}
    |V(\xi)|^2 \,
    |\det(\Jac T)| \, \d\xi.
  \end{equation*}
  Since, on $\til{\Box}$, we have
  \[
  \left(\frac{\sqrt{7}}{2}\delta\right)^d\leq
  |\det(\Jac T)|
  =
  (2\delta)^d
  \prod_{j=1}^d \cos(\xi_j)
  \le
  (2\delta)^d,
  \]
  we directly infer~\eqref{eq:tri-cov-l2}.
  Let us now estimate the $H^1$-seminorm. Using the chain rule,
  \begin{align*}
    |v|_{1, \Box(x_0,\tfrac{3}{2} \delta)}^2
    = |V \circ T^{-1}|_{1, \Box(x_0,\tfrac{3}{2} \delta)}^2
    &= \int_{\Box(x_0,\tfrac{3}{2} \delta)}
    \bigl|
    \nabla \bigl[V \circ T^{-1}\bigr](x)
    \bigr|^2 \, \d x\\
    &= \int_{\Box(x_0,\tfrac{3}{2} \delta)}
    \bigl|
    [\Jac T^{-1}]^\top
    \, \nabla V \circ T^{-1}(x)
    \bigr|^2 \, \d x.
  \end{align*}
  By definition of $T$, the Jacobian of $T^{-1}$ is given by
  \[\Jac T^{-1}(x)=\mathrm{diag}\left(\frac{1}{\sqrt{(2\delta)^2-(x_j-x_{0,j})^2}}\right).\]
  On $\Box(x_0,\tfrac{3}{2}\delta)$, we hence have the uniform bounds
  \[[\Jac T^{-1}][\Jac T^{-1}]^\top\eta\cdot\eta\geq\frac{1}{4\delta^2}|\eta|^2,\qquad\|[\Jac T^{-1}]^\top\|^2
  \le
  \frac{4}{7\delta^2}.\]
  Therefore,
  \[\frac{7}{4}\delta^2|v|_{1, \Box(x_0,\tfrac{3}{2} \delta)}^2\leq\int_{\Box(x_0,\tfrac{3}{2} \delta)}
  \bigl|\nabla V \circ T^{-1}(x)
  \bigr|^2 \, \d x\leq 4\delta^2|v|_{1, \Box(x_0,\tfrac{3}{2} \delta)}^2.\]
  Performing a last change of variables, we finally infer~\eqref{eq:tri-cov-h1}.
\end{proof}

\begin{lem}[Comparison of norms under a radial dilation] \label{le:radial}
  Let $X$ be a bounded subset of $\R^d$ that is star-shaped with respect to a ball $B(x_0,\varrho h_X)$ for some $\varrho\in(0,\frac12]$. Let $(r,\omega)$ denote the hyperspherical coordinates system centered at $x_0$.
  Let $R:\S^{d-1}\to\R_+^*$ denote the radial representation of $\partial X$ in the latter system.
  Let $v\in H^1(X)$ and let
  \[
  \Psi: B(x_0,\varrho h_X) \to X, \qquad\qquad \Psi(t\omega) \defi \frac{t}{\varrho h_X} R(\omega)\, \omega, \quad t\in(0,\varrho h_X),\ \omega\in \S^{d-1},
  \]
  be a one-to-one change of variables. Define $V\defi v\circ\Psi:B(x_0,\varrho h_X)\to\R$.
  Then, there holds
  \begin{equation} \label{eq:radial}
    \varrho^{d} \Vert v \Vert_{X}^2 \leq \|V\|_{B(x_0,\varrho h_X)}^2 \leq \Vert v \Vert_X^2, \qquad  |V|_{1, B(x_0,\varrho h_X)}^2
    \le \frac{d+C_{\rm gra}^2(\varrho)}{\varrho^2}\, |v|_{1, X}^2,
  \end{equation}
  where $C_{\rm gra}(\varrho)$ is defined in Proposition~\ref{pr:grad}.
\end{lem}

\begin{proof}
  \underline{$L^2$-norm:} We have
  \[
  \|V\|_{B(x_0,\varrho h_X)}^2
  =  \int_{\S^{d-1}} \int_0^{\varrho h_X} |v(\Psi(t\omega))|^2 \, t^{d-1} \d t \,\d s_\omega.
  \]
  Performing, for fixed $\omega$, the change of variable $r = \frac{R(\omega)}{\varrho h_X} t$ yields
  \[\|V\|_{B(x_0,\varrho h_X)}^2 = \int_{\S^{d-1}} \int_0^{R(\omega)}  \vert v(r\omega)\vert^2 \left ( \frac{\varrho h_X}{R(\omega)} \right)^d r^{d-1} \d r\, \d s_\omega.\]
  Since $\varrho h_X \le R(\omega) \le h_X$, 
  \[\varrho^{d} \Vert v \Vert_{X}^2 \leq \|V\|_{B(x_0,\varrho h_X)}^2 \leq \Vert v \Vert_X^2.\]
  
  \underline{$H^1$-seminorm:} We have
  \[\nabla V
  =
  [\Jac\Psi]^\top
  \nabla v\circ\Psi,\]
  where, in the local hyperspherical basis, there holds
  \[[\Jac\Psi]^\top =
  \begin{pmatrix}
    \frac{R}{\varrho h_X} & 0_{1,d-1} \\
    \frac{1}{\varrho h_X}\nabla R & \frac{R}{\varrho h_X} I_{d-1,d-1}
  \end{pmatrix}.\]
  We may thus infer that
  \begin{align*}
    |\nabla V(t\omega)|^2&\leq\|[\Jac\Psi]^\top\|_{\rm F}^2\;|(\nabla v\circ\Psi)(t\omega)|^2\\
    &\leq\left(d\left(\frac{R(\omega)}{\varrho h_X}\right)^2+\left(\frac{|\nabla R(\omega)|}{\varrho h_X}\right)^2\right)|(\nabla v\circ\Psi)(t\omega)|^2.
  \end{align*}
  Leveraging the uniform bound on $|\nabla R|$ from Proposition~\ref{pr:grad}, and the fact that $R(\omega)\leq h_X$, then yields    
  \[|\nabla V(t\omega)|^2\leq\frac{d+C_{\rm gra}^2(\varrho)}{\varrho^2}|\nabla v(\Psi(t\omega))|^2.\]
  The estimate~\eqref{eq:radial} finally follows from the same change of variable as in the $L^2$ case.
\end{proof}

\section{Dependency of $\gamma$ with respect to $\varrho$} \label{ap:gamma}

This appendix is referenced in Remark~\ref{re:gamma}.
Our proof's strategy is valid in any dimension.
Recall the definition~\eqref{eq:Ghat} of the function $\hat{G}:\bar{B(x_0,1)}\to [0,1]$. We aim to minimize this function. Then, the value of $\gamma>0$ is given by $\gamma=(1+\varrho/2)^{-d}\sqrt{m}$ with $m=\min_{\bar{B(x_0,1)}}\hat{G}$.
Minimizing $\hat{G}$ for an arbitrary dimension does not seem straightforward. Here, we treat the cases of dimensions $2$ and $3$.
\begin{itemize}
  \item[$\bullet$] $d=2$: we define the $3$ vertices of the equilateral triangle as
    \[\hat{a}_0\defi x_0+\frac{\varrho}{2}\big(1,0\big),\qquad\hat{a}_1\defi x_0+\frac{\varrho}{2}\big(-\frac{1}{2},\frac{\sqrt{3}}{2}\big),\qquad\hat{a}_2\defi x_0+\frac{\varrho}{2}\big(-\frac{1}{2},-\frac{\sqrt{3}}{2}\big).\]
    A direct calculation yields
    \[\hat{G}(\hat{x})=\frac{3\varrho^2}{8}\left(|\hat{x}-x_0|^2+\frac{\varrho^2}{8}\right),\]
    whose unique minimum is attained at $\hat{x}=x_0$, with value $m=\hat{G}(x_0)=\frac{3\varrho^4}{64}$. It comes
    \[\gamma=\frac{\sqrt{3}\varrho^2}{8\left(1+\nicefrac{\varrho}{2}\right)^2}\geq\frac{2\sqrt{3}}{25}\varrho^2.\]
  \item[$\bullet$] $d=3$: we define the $4$ vertices of the regular tetrahedron as
    \begin{align*}
      \hat{a}_0&\defi x_0+\frac{\varrho}{2\sqrt{3}}\big(1,1,1\big),\quad&\hat{a}_1&\defi x_0+\frac{\varrho}{2\sqrt{3}}\big(1,-1,-1\big),\\
      \hat{a}_2&\defi x_0+\frac{\varrho}{2\sqrt{3}}\big(-1,1,-1\big),\quad&\hat{a}_3&\defi x_0+\frac{\varrho}{2\sqrt{3}}\big(-1,-1,1\big).
    \end{align*}
    A tedious yet straightforward calculation yields
    \[\hat{G}(\hat{x})=\frac{\varrho^4}{9}
    \left(|\hat{x}-x_0|^2+\frac{\varrho^2}{12}\right),\]
    whose unique minimum is attained at $\hat{x}=x_0$, with value $m=\hat{G}(x_0)=\frac{\varrho^6}{108}$. It comes
    \[\gamma=\frac{\varrho^3}{6\sqrt{3}\left(1+\nicefrac{\varrho}{2}\right)^3}\geq\frac{32}{375\sqrt{3}}\varrho^3.\]
\end{itemize}

\end{document}